\documentclass[11pt]{amsart}
\usepackage[T1]{fontenc} 
\usepackage{amsmath,amsthm,amsfonts,amssymb,bm,graphicx,xcolor,mathtools}
\usepackage{tikz-cd}

\usepackage
{hyperref}
\hypersetup{colorlinks=true,citecolor=blue,linkcolor=blue,urlcolor=blue,
pdfstartview=FitH }

\theoremstyle{plain}
\newtheorem{theorem}{Theorem}
\newtheorem{lemma}{Lemma}
\newtheorem{cor}[lemma]{Corollary}
\newtheorem{prop}{Proposition}
\mathtoolsset{showonlyrefs=true}
\newtheorem{definition}{Definition}
\newtheorem{example}{Example}

\newtheorem{remark}{Remark}

\renewcommand{\geq}{\geqslant}
\renewcommand{\leq}{\le}

\newcommand{\bdd}{\begin{center}\begin{tikzcd}}
\newcommand{\bd}{\begin{tikzcd}}
\newcommand{\edd}{\end{tikzcd}\end{center}}
\newcommand{\ed}{\end{tikzcd}}
\newcommand{\bdp}{\begin{center}\begin{tikzpicture}}
\newcommand{\edp}{\end{tikzpicture}\end{center}}
\newcommand{\bi}{\begin{itemize}}
\newcommand{\ei}{\end{itemize}}
\newcommand{\bt}{\begin{tikzpicture}}
\newcommand{\et}{\end{tikzpicture}}
\newcommand{\ba}{\[\begin{aligned}}
\newcommand{\ea}{\end{aligned}\]}
\newcommand{\bp}{\begin{pmatrix}}
\newcommand{\ep}{\end{pmatrix}}
\newcommand{\bv}{\begin{vmatrix}}
\newcommand{\ev}{\end{vmatrix}}
\newcommand{\bb}{\begin{bmatrix}}
\newcommand{\eb}{\end{bmatrix}}
\newcommand{\bB}{\begin{Bmatrix}}
\newcommand{\eB}{\end{Bmatrix}}
\newcommand{\bea}{\begin{enumerate}[label=(\alph*)]}
\newcommand{\ber}{\begin{enumerate}[label=(\roman*)]}
\newcommand{\ben}{\begin{enumerate}[label=(\arabic*)]}
\newcommand{\ee}{\end{enumerate}}

\numberwithin{equation}{section}

\makeatletter
\def\Ddots{\mathinner{\mkern1mu\raise\p@
\vbox{\kern7\p@\hbox{.}}\mkern2mu
\raise4\p@\hbox{.}\mkern2mu\raise7\p@\hbox{.}\mkern1mu}}
\makeatother
\makeatletter
\DeclareRobustCommand\widecheck[1]{{\mathpalette\@widecheck{#1}}}
\def\@widecheck#1#2{%
    \setbox\z@\hbox{\m@th$#1#2$}%
    \setbox\tw@\hbox{\m@th$#1%
       \widehat{%
          \vrule\@width\z@\@height\ht\z@
          \vrule\@height\z@\@width\wd\z@}$}%
    \dp\tw@-\ht\z@
    \@tempdima\ht\z@ \advance\@tempdima2\ht\tw@ \divide\@tempdima\thr@@
    \setbox\tw@\hbox{%
       \raise\@tempdima\hbox{\scalebox{1}[-1]{\lower\@tempdima\box
\tw@}}}%
    {\ooalign{\box\tw@ \cr \box\z@}}}
\makeatother

\begin{document}

\author{Edgar Assing}
\address{Mathematisches Institut, Endenicher Allee 60, 53115 Bonn, Germany}
\email{assing@math.uni-bonn.de}
 
\author{Valentin Blomer}
\address{Mathematisches Institut, Endenicher Allee 60, 53115 Bonn, Germany}
\email{blomer@math.uni-bonn.de}

 \title{Simultaneous equidistribution, periods and subconvexity}

\thanks{Both authors are supported by DFG grant  EXC-2047/1 - 390685813 and by ERC Advanced Grant 101054336}


\begin{abstract} We show simultaneous equidistribution of  generalized Hirzebruch--Zagier divisors of growing volume in a product of two compact Shimura surfaces over distinct real quadratic fields. We also show subconvexity of Asai $L$-functions twisted by ${\rm GL}(2)$ cusp forms of growing level. 
\end{abstract}


\setcounter{tocdepth}{2}  \maketitle 

\maketitle

\section{Introduction}

 \subsection{Equidistribution}
Consider a sequence of spaces $Y_D \subseteq X$, where we think of $Y_D$ as growing in some quantitative sense with a parameter $D$. A typical situation arising in number theory is the case of a Shimura variety $X$ containing special subvarieties $Y_D$. The simplest prototype is the modular curve $X = {\rm SL}_2(\Bbb{Z}) \backslash \Bbb{H}$ parametrizing isomorphism classes of elliptic curves over $\Bbb{C}$ (i.e.\ tori) with special subvarieties $Y_D$  of Heegner points with discriminant $-D$ parametrizing CM-elliptic curves, i.e.\ curves admitting a special endomorphism. In terms of algebraic groups, this example corresponds to an embedding ${\rm SO}(2) \hookrightarrow {\rm SO}(2, 1)$. 
It is a natural question to investigate the distribution of $Y_D$ inside $X$ as $D$ grows and ask for Zariski denseness or, more strongly, equidistribution, which one can try to approach by arithmetic, analytic or dynamical techniques.  

\medskip

If equidistribution of $Y_D \subseteq X$, $D \rightarrow \infty$, is known, one can ask finer questions. 
The next generation of equidistribution, 
put forward by Michel and Venkatesh \cite{MV}, concerns \emph{simultaneous equidistribution}: suppose that it is possible to embed the sequence $Y_D$ (or some subsequence) into two different spaces $X_1, X_2$, in each of which it equidistributes individually, does it also equidistribute in the product space $X_1 \times X_2$?

\medskip

The analytic approach to equidistribution problems has Weyl's criterion as a starting point, and one has to bound basic periods of the shape $\int_{Y_D} \Phi$ for $\Phi \in L^2(X)$. 
For simultaneous equidistribution, we have to study joint periods $\int_{Y_D} \Phi_1 \Phi_2$ with $\Phi_j \in L^2(X_j)$. In favourable cases, such periods can be related to $L$-functions. In the motivating example described above, the basic period is essentially $D^{-1/4} L(1/2, \Phi \times \chi_D)^{1/2}$ for a Maa{\ss} form $\Phi$, and equidistribution follows from subconvexity for the central $L$-value. This is Duke's theorem \cite{Du}; he used a related, but slightly different argument. 
The joint periods, however, cannot be expressed as a single $L$-value; at best they can be related to a fractional moment of $L$-values by Parseval; see e.g.\ \cite{BB}. 

\medskip

In this paper we present an axiomatic framework to establish   simultaneous equidistribution as well as subconvexity of the underlying $L$-functions, provided   that the basic equidistribution result is available with some uniformity. In this way, we hope to contribute to the fruitful interplay of analytic number theory and homogeneous dynamics that has proved to be quite powerful for equidistribution results of various kinds.  
In terms of algebraic groups, the examples that we work out in detail in the present paper are versions of the embedding ${\rm SO}(3) \hookrightarrow {\rm SO}(4)$, namely a locally symmetric space given by a quaternion algebra over a quadratic number field, with growing locally symmetric spaces given by a quaternion algebra over $\Bbb{Q}$ inside. The prototype of this construction is a Shimura curve of growing level inside a  Shimura surface over a quadratic number field.  We proceed to state our main results in this set-up.

\subsection{Asai $L$-functions}

Let $F/\Bbb{Q}$ be a quadratic extension with ring of integers $\mathfrak{o}_F$, and let $\Phi$ be a Maa{\ss}   form for  ${\rm GL}_2$ over $F$.  The Asai lift, first investigated by Asai \cite{As}, associates to $\Phi$ an automorphic form on ${\rm GL}(4)$ over $\Bbb{Q}$. Up to finitely many Euler factors, its $L$-function is given  by
$$\zeta(2s)\sum_{n}  \frac{\lambda_{\Phi}((n))}{n^s}.$$
Let $D$ be a squarefree integer with an even number of prime factors coprime to $\text{disc}(F)$  and let $\phi$ be an automorphic newform of Maa{\ss} type for $\Gamma_0(D)\subseteq {\rm SL}_2(\Bbb{Z})$ and consider the degree 8 Rankin--Selberg $L$-function $L(s, \text{As}(\Phi) \times \phi).$ If $\Phi$ is fixed and the archimedean parameter $t_{\phi}$ of $\phi$ is also fixed, its conductor is of size $D^4$. 
Analytic results for $L$-functions on ${\rm GL}(4) \times {\rm GL}(2)$ are quite rare; we mention here only \cite{BLM} and \cite{LQ}, both of which treat archimedean families. 
Our first result establishes non-vanishing and subconvexity for this family of $L$-functions of degree 8. 
We need the following notation for admissible levels: Let
$$\text{Adm}(F) = \{1 < D' \in \Bbb{N} \text{ squarefree} : D'  \text{ is composed only of  split primes}\}$$
and for $D' \in \text{Adm}(F)$ let 
 $$\text{Adm}(D', F) = \{D \in \Bbb{N}: D' \mid D, \mu(D) = 1, D/D' \text{ is composed only of inert primes}\}.$$

 \begin{theorem}\label{thm1} Fix a quadratic extension $F/\mathbb{Q}$. Let $D' \in {\rm Adm}(F)$ and  $D \in  {\rm Adm}(D', F)$. Let $\Phi$ be a cuspidal Hecke-Maa\ss\  newform for $\mathrm{PGL}_2(F)$ of level $(D') \subseteq \mathfrak{o}_F$ and spectral parameter $t_{\Phi}$. 
 
 a)  Whenever $D$ is sufficiently large, there exists a cuspidal Hecke-Maa\ss\  newform $\phi$ of $\mathrm{PGL}_2(\mathbb{Q})$ of level $D$ such that
 $$L(1/2, \text{{\rm As}}(\Phi) \times \phi)  \not= 0.$$

 b) There exists $\delta > 0$ such that  the following holds: let $\phi$ be  a cuspidal Hecke-Maa\ss\  newform of $\mathrm{PGL}_2(\mathbb{Q})$ of level $D$ and spectral parameter $t_{\phi}$. Suppose that the local root number condition from \eqref{eq:def_pairity constraing} holds.  Then 
 $$L(1/2, \text{{\rm As}}(\Phi) \times \phi) \ll_{F,D', t_{\Phi}, t_{\phi}} D^{1 - \delta}.$$
\end{theorem}





Subconvexity for general ${\rm GL}(4) \times {\rm GL}(2)$ convolutions in the level aspect is currently not known. Our proof uses an amplified period formula as a starting point. A more traditional  approach via an approximate functional equation and the Kuznetsov formula for the family of forms of level $D$ does not seem to be straightforward. 

\begin{remark}
For the sake of this introduction we phrased the subconvexity result using classical Maa\ss\  forms  on ${\rm PGL}_2$. The underlying proof works with maximal orders in quaternion algebras $B_1$ over $\Bbb{Q}$ and $B_2$ over $F$, with $B_1$ indefinite and $B_2$ a division algebra. The conditions $D' \in \text{\rm Adm}(F)$ and $D \in \text{{\rm Adm}}(D', F)$   ensure that $B_1$ embeds in $B_2$.  In principle, our method allows for more general level structures, which would relax the conditions posed on $D'$ and $D$. One can also allow more general constructions at $\infty$ and include holomorphic forms (if $F$ is real quadratic).  We leave it to the interested reader to explore the limits of the approach.
\end{remark}

\subsection{Moduli spaces}\label{moduli} Our most general equidistribution theorem is given in Theorem \ref{thm-general} below. Embeddings of quaternion algebras over $\Bbb{Q}$ into quaternion algebras over quadratic fields allow for various interpretations as explicit moduli spaces. Hirzebruch and Zagier \cite{HZ} (see also \cite{HvdG}) pioneered the investigation of embeddings of modular curves in Hilbert modular surfaces. We follow here the discussion of the generalization of this construction presented in \cite[Sections 0 \& 1]{KR}. 

\medskip

Let $(V, Q)$ be an anisotropic quadratic space over $\Bbb{Q}$ of signature $(2, 2)$ whose determinant is not a square. The 16-dimensional Clifford algebra $C(V)$ decomposes as $C(V) = C^+(V) \oplus C^-(V)$, and we can identify $C^+(V)$ with a division quaternion algebra $B_2$ over a real quadratic field $F$.   Kudla--Rapoport realize the adelic quotient   (a quaternionic Hilbert-Blumenthal surface) 
$$\mathcal{X}_{\mathcal{K}} := \text{GSpin}(V)(\Bbb{Q}) \backslash \text{GSpin}(V)(\Bbb{A}) / \Bbb{R}_{>0}\mathcal{K}_{\infty} \mathcal{K}_f $$
where $\mathcal{K}_{\infty}$ is the standard maximal compact subgroup of $\text{GSpin}(V)(\Bbb{R})$ and $\mathcal{K}_f$ is a compact open subgroup of $\text{GSpin}(V)(\Bbb{A}_f)$, as the following moduli space:
it parametrizes  abelian varieties $A$ of dimension 8 with a given (not necessarily principal) polarization $\lambda$, a given action $\iota$  of $C(V) \otimes F$ on $\text{End}(A) \otimes \Bbb{Q}$ and a given $\mathcal{K}_f$-level structure $\bar{\eta}$. 

 Inside this space we have those varieties admitting a special endomorphism $j$ in the sense of \cite[Definition 1.1]{KR} (again for a given level structure $\omega$) that by definition Galois commutes with the  $C(V) \otimes F$-action and is self-adjoint for the Rosati involution. This construction can be seen as a higher-dimensional version of elliptic curves with CM inside all elliptic curves. 
  Such a special endomorphism $j$ necessarily satisfies (under suitable normalization) $j^2 = m \, \text{id}_A$ for an integer\footnote{The integer $m$ is closely related to the discriminant of $B_1$, but we do not need the details.} $m$. 
  
These subvarieties can be realized as follows. Let $x \in V$ be such that $Q(x) > 0$. Then $x^{\top}$ has signature $(1, 2)$  and $B_1 = C^+(x^{\top})$ is an indefinite quaternion algebra over $\Bbb{Q}$ with $B_2 \cong B_1 \otimes F$, in particular $B_1 \hookrightarrow B_2$. In addition,   choose $h \in \text{GSpin}(V)(\Bbb{A}_f)$ to determine a level structure. 
Then the image of 
$$ \mathcal{Y}=\text{GSpin}(V)_x(\Bbb{Q}) \backslash \text{GSpin}(V)_x(\Bbb{A})/\Bbb{R}_{>0}\mathcal{K}_{x, \infty}\mathcal{K}_{x, h, f}$$
in $\mathcal{X}_{\mathcal{K}}$, where $\text{GSpin}(V)_x$ is the stabilizer of $x$ and $\mathcal{K}_{x, h, f} =  \text{GSpin}_x(\Bbb{A}_f) \cap h \mathcal{K}_f h^{-1}$,  is a union of Shimura curves. 

\medskip

A classical equidistribution statement establishes the equidistribution of sequences $\mathcal{Y}  \in \mathcal{X}_{\mathcal{K}}$ as the discriminant $D$ of $B_1$ tends to infinity. This is known and follows, for instance,  essentially from Proposition \ref{eff_equi} below. 
Here we aim for a simultaneous equidistribution result.  

Fix two distinct real quadratic fields $F_1, F_2$ and  two totally indefinite quaternion division algebras $B_{2, i}/F_i$ getting two spaces $(\mathcal{X}_i)_{\mathcal{K}_i}$ for $i = 1, 2$. We make a few technical assumptions: 
\begin{itemize}
\item assume that the discriminants of $B_{2, i}$ are of the form $(D_i')$ with $D_i' \in \text{Adm}(F_i)$;
\item assume that discriminant of $B_1$ runs through numbers $D \in \text{\rm Adm}(D'_1, F_1) \cap \text{\rm Adm}(D_2', F_2)$;
\item assume that $(\mathcal{K}_f)_i = \text{GSpin}(V)(\Bbb{A}_f) \cap \widehat{\Bbb{O}}_i^{\times}$ corresponds to a maximal order $\Bbb{O}_i$ in $B_{2, i}$;
\item assume that the conjugating elements $h_1$ and $h_2$ are chosen such that $B_{1, p} \cap (h_i)_p (\Bbb{O}_i)_p (h_i)_p^{-1}$ is the same maximal order in $B_{1, p}$ for every $p$.
\end{itemize}
This gives us a sequence $\mathcal{Y}_D \subseteq (\mathcal{X}_1)_{\mathcal{K}_1} \times (\mathcal{X}_2)_{\mathcal{K}_2}$. We consider the image $Y_D \subseteq (X_1)_{K_1} \times (X_2)_{K_2}$ of this embedding induced by the map $\text{GSpin}(V) \rightarrow {\rm SO}(V)$, i.e. dividing out scalars.

\begin{theorem}\label{thm3} 
In the above set-up,  
$Y_D$ equidistributes in $(X_1)_{K_1} \times (X_2)_{K_2}$, as $D \rightarrow \infty$ through $D \in \text{\rm Adm}(D_1', F_1) \cap \text{\rm Adm}(D_2', F_2)$.
\end{theorem} 


\subsection{The axiomatic framework}\label{sec14}

We now sketch the general mechanism of the proof that applies in principle in much greater generality. Consider again a sequence of spaces $Y_D \subseteq X$ with $X$ compact and equip all spaces with probability measures. Suppose we know the following slightly generalized equidistribution statement: there are constants $\eta, A > 0$ such that for  a non-constant $L^2$-normalized eigenfunction $\Phi$ on a  congruence cover $X(n)$ we have 
\begin{equation}\label{1}
\int_{Y_D} \Phi \ll D^{-\eta} n^A.
\end{equation}
In the case of Duke's theorem, where for instance $Y_D$ is the set of Heegner points and $X$ is the modular surface, this is a deep result, essentially equivalent to subconvexity. For orthogonal groups of higher dimensions, this becomes in principle much easier (see e.g.\  \cite{Co}). In the generality required for Theorems \ref{thm1} and \ref{thm3}, we will use \cite{EMMV}. Nevertheless finer equidistribution problems such as sparse or simultaneous equidistribution do not seem to benefit from this.

Let us also assume that   an Ichino-Ikeda formula is available: for eigenfunctions $\Phi$ on $X$ and $\phi$ on $Y_D$ we have 
\begin{equation}\label{3}
|\langle \Phi|_{Y_D}, \phi\rangle |^2  \approx \frac{1}{\deg D} L(1/2, \Phi \times \phi)
\end{equation}
where $\deg D \asymp D^{O(1)}$ is some measure for the ``growth'' of $Y_D$ in the sense that a spectral expansion over $\hat{Y}_D$ has about $\deg D$ elements that contribute non-negligibly. In addition we assume that the right hand side is rapidly decaying with the spectral parameter of $\phi$. Suppose that the conductor of $\Phi \times \phi$ is $(\deg D)^4$, so that subconvexity implies decay of twisted periods. 
Finally, let $T_n$ denote a ``Hecke-type'' operator on $Y_D$. For an eigenfunction $\Phi$ consider the product 
\begin{equation}\label{2}
   \Psi_n :=  \Phi|_{Y_D} \cdot \overline{T_n \Phi|_{Y_D}}.
   \end{equation}
Suppose that this is the restriction of some function, also denoted by $\Psi_n$, on some congruence cover $X(n)$. We write
$$\xi_n := \sqrt{n} \int_{X(n)} \Psi_n.$$
The key is the following spectral expansion of the twisted averaged period. By Parseval and the definition \eqref{2} we have
\begin{equation*} 
  \sum_{\phi\in \hat{Y}_D} |\langle \Phi|_{Y_D} , \phi  \rangle|^2 \lambda_{\phi}(n) =   \int_{Y_D} \Psi_n.
    \end{equation*}
By our assumption, $\Psi_n$ lives on some $X(n)$, and we can spectrally expand
$$\sum_{U \in \hat{X}(n)} \langle \Psi_n, U\rangle_{X(n)} \int_{Y_D} U.$$
By our assumption \eqref{1} this is negligible for $n$ a sufficiently small power of $\deg D$ unless $U$ is constant. So we conclude
\begin{equation}\label{spec}
\frac{1}{\deg D} \sum_{\phi\in \hat{Y}_D} L(1/2, \Phi \times \phi) \lambda_{\phi}(n) \approx  \sum_{\phi \in \hat{Y}_D} |\langle \Phi|_{Y_D} , \phi  \rangle|^2 \lambda_{\phi}(n)  \approx \frac{\xi_n}{\sqrt{n}} + O(D^{-\delta})\end{equation}
as long as $ n \ll D^{\delta} $ for some small $\delta$. The precise version of this is given in Theorem \ref{prop2} below. 

\medskip
 
\textbf{$L$-functions:} Taking $n=1$, we obtain
$$\frac{1}{\deg D} \sum_{\phi\in \hat{Y}_D} L(1/2,  \Phi \times \phi)  \approx \| \Phi \|^2_{X} = 1.$$
In particular, there exists $\phi$ such that $L(1/2, \Phi \times \phi) \not= 0$. 

   Coupling \eqref{spec} with an amplifier, we obtain
   $$L(1/2,  \Phi \times \phi) \ll D^{1-\delta}$$
   for some $\delta > 0$. This idea is discussed and developed in detail in \cite{Ve}. 

\medskip

 

\textbf{Joint equidistribution.}   We follow the ideas in \cite{BBR} that we sketch here, suppressing some details.   Suppose we embed $Y_D$ into two distinct spaces $X_1, X_2$. By Weyl's criterion and Parseval we want to show decay in
$$\mathcal{I} = \int_{Y_D} \Phi_1\Phi_2 = \sum_{u\in \hat{Y}_D} \langle \Phi_1, u \rangle \langle u,  \Phi_2 \rangle.$$
For numbers $x_1(p), x_2(p)$ to be defined later consider a mollifier
  \begin{displaymath}
\begin{split}
P(u) &= \exp\Big( \frac{1}{2} \sum_{p } \frac{(x_2(p) - x_1(p))\lambda_u(p)}{p^{1/2}}\Big)\\
& = \prod_{p} \Big(1 + \frac{\frac{1}{2}(x_2(p) - x_1(p)) \lambda_u(p)}{p^{1/2}} + \frac{\frac{1}{4}(x_2(p) -x_1(p))^2 \lambda_u(p)^2}{2p}  + \ldots\Big)\\
& = \sum_n \frac{\tilde{x}(n)\tilde{\lambda}_u(n)}{ 2^{\Omega(n)} \omega(n) n^{1/2}}
\end{split}
\end{displaymath}
where $\tilde{\lambda}_u$ is the completely multiplicative function with $\tilde{\lambda}_u(p) = \lambda_u(p)$, $\tilde{x}$ is the completely multiplicative function with $\tilde{x}(p) =x_2(p) - x_1(p)$ and $\omega$ is the  multiplicative function with $\omega(p^\alpha) = \alpha!$. Correspondingly we write $\tilde{T}_n = \prod_{p^{\alpha} \parallel n} T^{\alpha}_p$, which by the Hecke relations is a linear combination of Hecke operators.  For this modified Hecke operator, for $i=1, 2$ we write $$\tilde{\Psi}_i(n) := \Phi_i|_{Y_D} \cdot \overline{\tilde{T}_n \Phi_i|_{Y_D}}, \quad \tilde{\xi}_i(n) = \sqrt{n} \int_{X_i(n)} \tilde{\Psi}_i(n).$$ 
In reality we need to truncate the sum over $p$ suitably, and we don't take true exponentials, but only a suitable piece of the power series, so that after multiplying out also the $n$-sum is suitably truncated. 

\medskip

 We conclude
$$|\mathcal{I}| \leq  \Big( \sum_{u \in \hat{Y}_D} |\langle \Phi_1, u \rangle|^2 P(u) \Big)^{1/2}\Big( \sum_{u \in \hat{Y}_D} |\langle   \Phi_2, u \rangle|^2 P^{-1}(u) \Big)^{1/2}.$$
By (a small variation of) \eqref{spec}, the first parenthesis is
$$\mathcal{I}_1 := \sum_n \frac{\tilde{x}(n)}{ 2^{\Omega(n)} \omega(n) n^{1/2}}    \sum_{u \in \hat{Y}_D} |\langle \Phi_1, u \rangle|^2  \tilde{\lambda}_u(n) \approx  \sum_n \frac{\tilde{x}(n) \tilde{\xi}_1(n)}{ 2^{\Omega(n)} \omega(n) n } $$
 
We now need to assume a little more about $\tilde{\xi}_i(n)$, namely that it is multiplicative in $n$. By  Hecke relations, we should have
\begin{equation}\label{xi}
 \xi_i(p) = \lambda_{\Phi_i}(p) + O(p^{-1/2}), \quad \tilde{\xi}_i(p^2) =   p + O(p^{1/2})
 \end{equation}
along with soft bounds for higher prime powers.
   
Up to admissible error terms, we write the $n$-sum as an Euler product getting
$$\mathcal{I}_1 \approx  \prod_p \Big(1 +  \frac{(x_2(p) - x_1(p)) \xi_1(p)}{2p} + \frac{(x_2(p) - x_1(p))^2 }{8p} + \ldots \Big).$$
Similarly,
$$\mathcal{I}_2 \approx  \prod_p \Big(1 -  \frac{(x_2(p) - x_1(p)) \xi_2(p)}{2p} + \frac{(x_2(p) - x_1(p))^2  }{8p} + \ldots \Big),$$
so that 
$$\mathcal{I} \leq \mathcal{I}_1^{1/2} \mathcal{I}_2^{1/2} \ll  \prod_p \Big(1 - \frac{(x_2(p) - x_1(p))(\xi_2(p) - \xi_1(p))}{4p} +  \frac{(x_1(p) - x_2(p))^2  }{8p} \Big).$$
The optimal choice is
$$ x_i(p) = \xi_i(p) $$
so that
$$\mathcal{I}  \ll  \prod_p \Big(1 - \frac{ (\lambda_{ \Phi_1}(p)- \lambda_{\Phi_2}(p))^2}{8 p}\Big).$$
Here $p$ runs up to a small power of $  D$. If $\Phi_1$ and $\Phi_2$ are distinct, 
one should obtain
$$\mathcal{I} \ll (\log   D)^{-\delta}.$$

\medskip

\textbf{Acknowledgement.} We would like to thank Farrell Brumley for useful discussions throughout the development of this paper.

\medskip

\textbf{AI declaration.} 
The ideas, proofs and presentation are  due to the authors. 
We used AI for some light background review and a final correctness check. 

\section{Embedded curves and orthogonal groups}\label{sec2}

We now describe the general set-up and follow Jiang--Li--Zhang \cite{JLZ}.   Let generally   $F/\mathbb{Q}$ be a quadratic extension with $\text{Gal}(F/\Bbb{Q}) = \{1, \sigma\}$. We start with a quaternion algebra $B_1$ over $\mathbb{Q}$ of discriminant $D_{B_1}$ and a quaternion algebra $B_2$ over $F$ with discriminant $\mathfrak{d}_{B_2}$ such that $B_2 \cong B_1 \otimes F$; in particular there 
exists an embedding  
\begin{equation}
	\iota\colon B_1\to B_2\label{embedding}
\end{equation}
as $\mathbb{Q}$-algebras. In addition, 
\begin{itemize}
	\item we assume that $B_1$ is indefinite (i.e.\ split at infinity);  this is equivalent to $D_{B_1}$ having an even number of prime factors;
	\item we assume that $(D_{B_1},D_F)=1$;
	\item we assume that $B_2$ is non-split (i.e.\ $\mathfrak{d}_{B_2}\neq \mathfrak{o}_F$). 
\end{itemize}
This puts certain local restrictions on the discriminants $D_{B_1}$ and $\mathfrak{d}_{B_2}$; see \cite[Chapter~14, Exercise~19]{Vo}, namely $\mathfrak{d}_{B_2}$ is generated by a rational integer $D_{B_2} \in \text{Adm}(F)$ and $D_{B_1} \in \text{Adm}(D_{B_2}, F)$. These assumptions remain valid for the rest of the paper. 


\medskip

We associate the following algebraic groups over $\mathbb{Q}$:
\begin{equation}
	\mathbf{H}  = PB_1^{\times} \text{ and }\mathbf{G}^{\flat} = \mathrm{Res}_{F/\mathbb{Q}}(PB_2^{\times}).\nonumber
\end{equation}
Note that the embedding \eqref{embedding} gives rise to an embedding $\mathbf{H}\to \mathbf{G}^{\flat}$. If no confusion can arise we will simply identify $\mathbf{H}$ with its image in $\mathbf{G}^{\flat}$; in addition, our notation will not distinguish between objects and their projective images. We define a compact subgroup $K^{\flat}=K^{\flat}_{\infty}\cdot K^{\flat}_{\mathrm{f}}\subseteq \mathbf{G}^{\flat}(\mathbb{A})$ as follows. The archimedean part is 
\begin{equation}
	K_{\infty}^{\flat} = \begin{cases}
		\mathrm{SU}_2 &\text{ if }F_{\infty}=\mathbb{C}, \\
		\mathrm{SO}_2\times \mathrm{SO}_2 &\text{ if $F$ is totally real}.
	\end{cases} \nonumber
\end{equation}
To define the finite part of $K^{\flat}$, we let $\mathbb{O}$ denote the standard maximal order of $B_2$. Then 
\begin{equation}
	K^{\flat}_{\mathrm{f}} = \mathbb{A}_{F, \mathrm{f}}^{\times}\backslash \mathbb{A}_{F, \mathrm{f}}^{\times}\widehat{\mathbb{O}}^{\times} = \widehat{\mathfrak{o}}_F^{\times}\backslash \widehat{\mathbb{O}}^{\times} \nonumber
\end{equation}
are the projectivised (local) units in $\mathbb{O}$. We can factor this as $K_{\mathrm{f}}^{\flat}= \prod_p K_p^{\flat}$.

Given $g\in \mathbf{G}^{\flat}(\mathbb{A})$ we define
\begin{equation}
	U_{ g}= gK^{\flat}g^{-1}\cap \mathbf{H}(\mathbb{A})\nonumber
\end{equation}
as well as the local versions
\begin{equation}
		   U_{ g_v} = g_vK_v^{\flat}g_v^{-1}\cap \mathbf{H}(\mathbb{Q}_v) \text{ for places $v$ of $\mathbb{Q}$.}\nonumber
\end{equation}
Ultimately we want to restrict our attention to elements $g=(g_v)_v\in \mathbf{G}^{\flat}(\mathbb{A})$ such that $U_{ g}$ is a well-behaved compact subgroup of $\mathbf{H}(\mathbb{A})$. This motivates the following definition.

\begin{definition}[Aligned]
We call $g_{\infty}$ aligned if   after identifying $\mathbf{H}(\mathbb{R}) =  \mathrm{PGL}_2(\mathbb{R})$ we have $\mathrm{SO}_2\subseteq U_{g_{\infty}}$. If $p$ is a (finite) prime of $\mathbb{Q}$, we call $g_{p}$ aligned if there is a maximal order $\mathcal{O}_p\subseteq B_{1,p}$ such that $U_{ g_{p}} = \mathbb{Z}_p^{\times}\backslash \mathcal{O}_p^{\times}$. 
We call $g=(g_v)_v\in \mathbf{G}^{\flat}(\mathbb{A})$  aligned if $g_v$ is aligned for all places $v$ of $\mathbb{Q}$.
\end{definition}

This terminology is motivated by \cite{BBK} where a similar notion is used. See Section~7 in loc.\ cit.\ for more details.  Note that alignment puts heavy constraints on the components of $g$. Indeed, at infinity this is discussed in \cite[Lemma~2.1.2]{JLZ} for some cases.  
We introduce the following measure of complexity:

\begin{definition}[Discriminant]\label{loc_disc}
For $g_p\in \mathbf{G}^{\flat}(\mathbb{Q}_p)$ there is an order $\mathcal{O}_{g_p}\subseteq B_{1,p}$ such that
\begin{equation}
	\iota(\mathcal{O}_{g_p}) = \iota(B_{1,p})\cap g_p \mathbb{O}_pg_p^{-1}.\nonumber
\end{equation}
We define the discriminant (ideal) $\delta_{g_p}\subseteq \mathbb{Z}_p$ of $g_p$ to be the reduced discriminant ideal of $\mathcal{O}_{g_p}$.\footnote{The discriminant (ideal) is computed with respect to the canonical pairing $(x,y)\mapsto \mathrm{Tr}_{B_1/\mathbb{Q}_p}(xy)$.} If $g_p$ is clear from the context, then we simply write $\delta_p$ instead of $\delta_{g_p}$. Globally we write $\delta_g$ for the ideal in $\mathbb{Z}$ such that $\delta_g\otimes \mathbb{Z}_p = \delta_{g_p}$ for all $p$.
\end{definition}

Note that $U_{ g_p} = \mathbb{Q}_p^{\times}\backslash \mathbb{Q}_p^{\times}\mathcal{O}_{g_p}^{\times}$ for aligned $g_p$. Given $k\in \mathbb{Z}_{\geq 0}$ we define 
\begin{equation}
	\mathcal{O}_{g_p}(p^k) = \{ x\in \mathcal{O}_{g_p} \colon  \mathrm{Nr}_{B_1}(x)\mathbb{Z}_p = p^k\mathbb{Z}_p\}.\nonumber
\end{equation}
Note that this set is left- and right-$\mathcal{O}_{g_v}^{\times}$ invariant.

A partial classification for elements in  $\mathbf{G}^{\flat}(\mathbb{Q}_p)$ that have a certain discriminant can be found in \cite[Lemma~2.1.3]{JLZ}. We only remark that $g_p$ is aligned if and only if $\delta_{g_p} = D_{B_1}\mathbb{Z}_p$.  Globally, if $g$ is aligned, then $\delta_g=D_{B_1}\mathbb{Z}$. Let us discuss some illustrative (local) examples.

\begin{example}\label{split}
Let $p$ be a prime that is split in $F$ and consider the situation where $B_{1,p} = \mathrm{Mat}_{2}(\mathbb{Q}_p)$, 
\begin{equation}
 B_{2,p} = \mathrm{Mat}_{  2}(F\otimes \mathbb{Q}_p) = \mathrm{Mat}_{  2}(\mathbb{Q}_p) \times \mathrm{Mat}_{  2}(\mathbb{Q}_p) \nonumber
\end{equation}
and $\iota\colon B_{1,p}\to B_{2,p}$ is given by $\iota(h)=(h,h)$. Then  $\mathbb{O}_p = \mathrm{Mat}_{  2}(\mathbb{Z}_p)\times \mathrm{Mat}_{  2}(\mathbb{Z}_p)$.

Suppose that $g_p=(g_1,g_2)\in \mathbf{G}^{\flat}(\mathbb{Q}_p)$ such that $\det(g_1)=\det(g_2)$.  Without loss of generality we can take $g_1=a(y)n(x_1)$ and $g_2=a(y)n(x_2)$ with the usual matrices $a(y)=\mathrm{diag}(y,1)$, $n(x)=\left(\begin{bmatrix} 1 & x \\ 0 & 1 \end{bmatrix}\right)$. Put $x_2-x_1 = x_0p^{-k}$ with $x_0\in \mathbb{Z}_p^{\times}$ and $k> 0$ or $x_0 \in \Bbb{Z}_p$ and $k=0$. By direct computation one verifies that
\begin{equation}
	\mathcal{O}_{g_p}  = g_2\mathfrak{O}_{-x_0,k}g_2^{-1} = g_1\mathfrak{O}_{x_0,k}g_1^{-1}, \nonumber
\end{equation}
where
\begin{equation}
	\mathfrak{O}_{x_0,k} = \left\{\left(\begin{matrix} a & b \\ cp^k & d \end{matrix} \right)\colon a,b,c,d\in \mathbb{Z}_p,\, a-d\equiv x_0c\, (\text{\rm mod } p^k) \right\}. \label{eq:deforder}
\end{equation}
This order has reduced discriminant $p^{2k}\mathbb{Z}_p$. In particular, $g_p$ is aligned if and only if $k=0$.
\end{example}

\begin{example}\label{non-split}
Suppose $p\neq 2$ is inert in $F$. Write $F\otimes \mathbb{Q}_p=F_{\mathfrak{p}}$ and $\mathfrak{o}_{F}\otimes \mathbb{Z}_p = \mathfrak{o}_{F,\mathfrak{p}}$. This is a quadratic extension of $\mathbb{Q}_p$. We consider the situation where $B_{1,p} = \mathrm{Mat}_{  2}(\mathbb{Q}_p)$ and $B_{2,p} =\mathrm{Mat}_{  2}(F_{\mathfrak{p}})$ as well as $\mathbb{O}_p = \mathrm{Mat}_{2}(\mathfrak{o}_{F,\mathfrak{p}})$. The embedding $\iota$ is obtained by extending the inclusion $\mathbb{Q}_p \subseteq F_{\mathfrak{p}}$ in the obvious way.

Let $g_p\in \mathbf{G}^{\flat}(\mathbb{Q}_p)$ with $\det(g_p)\in \mathbb{Q}_p^{\times}$. Thus, without loss of generality we can take $g_p=a(y)n(x)$ with $x\in F_{\mathfrak{p}}$ and $y\in \mathbb{Q}_p^{\times}$. We write $x=x_1+x_2\sqrt{u}$ and assume that $\sqrt{u}\in \mathfrak{o}_{F,\mathfrak{p}}^{\times}$ is a traceless element with minimal valuation. We then set $k=\max(0,-v(x_2))$. By direct computation we find that
\begin{equation}
	\mathcal{O}_{g_p} = a(y)n(x_1) \widetilde{\mathfrak{O}}_{x_2^2u,k}n(-x_1)a(y)^{-1}, \nonumber
\end{equation}
with
\begin{equation}
		\widetilde{\mathfrak{O}}_{z,k} = \left\{\left(\begin{matrix} a & b \\ cp^k & d \end{matrix} \right)\colon a,c,d\in \Bbb{Z}_p,\, a-d \in p^k\mathbb{Z}_p \text{ and }b\in cp^kz+\mathbb{Z}_p \right\}. \label{eq:deforder1}
\end{equation}
Again we conclude that $g_p$ is aligned if and only if $k=0$. Note that in this case $g_p\in \mathbf{H}(\mathbb{Q}_p)K_p^{\flat}$.
\end{example}
\medskip

We now define two spaces. Let us write $F = \Bbb{Q}(\sqrt{d})$. First, let 
\begin{equation}
	W = \{ X\in B_1\colon \mathrm{Tr}_{B_1/\mathbb{Q}}(X) = 0 \}.\nonumber
\end{equation}
Then $(W, d\mathrm{Nr}_{B_1/\mathbb{Q}}\vert_W)$ is a quadratic space of dimension $3$ over $\mathbb{Q}$. It is well known that 
\begin{equation}
	\mathbf{H} \cong \mathrm{SO}(W).\nonumber
\end{equation}
We record the exact sequence
\begin{equation}
	1 \to \textrm{GL}_1 \to \textrm{GSpin}(W) \to \mathbf{H} \to 1 \nonumber
\end{equation}
over $\mathbb{Q}$ and define
\begin{equation}
	\mathbf{H}' = \textrm{Spin}(W) = \{ g\in \textrm{GSpin}(W)\colon \nu(g)=1\}. \nonumber
\end{equation} 

\medskip

We will now define a second quadratic space. To do so,   we write $X\mapsto X^{\sigma}$ for the action of the non-trivial Galois element $\sigma$ on $B_2$. There is a canonical involution $X\mapsto X^{\tau}$ such that
\begin{equation}
	X^{-1} = \frac{1}{\mathrm{Nr}_{B_2/F}(X)}\cdot X^{\tau} \text{ for }X\in B_2^{\times}.\nonumber
\end{equation}
We define 
\begin{equation}
	V = \{ Y\in B_2 \colon Y^{\sigma} = Y^{\tau}\}.\nonumber
\end{equation}
This leads to a $4$-dimensional quadratic space $(V,\mathrm{Nr}_{B_2/F})$ over $\mathbb{Q}$. We let
\begin{equation}
	\mathbf{G}\cong  \mathrm{SO}(V).\nonumber
\end{equation}
We have the short exact sequence 
\begin{equation}
	1 \to \textrm{GL}_1 \to \textrm{GSpin}(V) \to \mathrm{SO}(V) \to 1 \nonumber
\end{equation}
over $\mathbb{Q}$. Let $\mathbf{Z}^{\circ}$ denote the connected component of the center of $ \textrm{GSpin}(V)$, which we identify with $\textrm{GL}_1$. Let $\nu\colon  \textrm{GSpin}(V) \to  \mathbb{G}_m$ denote the spinor norm and note that $\nu(z) = z^2$ for $z\in \mathbf{Z}^{\circ}$. We write
\begin{equation}
	\mathbf{G}' = \textrm{Spin}(V) = \{ g\in \textrm{GSpin}(V)\colon \nu(g)=1\}. \nonumber
\end{equation} 
Note that $\mathbf{G}'$ is the simply connected cover of $\mathrm{SO}(V)$, which in our rudimentary case is a double cover. Let $\mathbf{G}(\mathbb{A})^+\subseteq \mathbf{G}(\mathbb{A})$ denote the image of $\mathbf{G}'(\mathbb{A})$. This is a closed normal subgroup. Spin groups (as well as the orthogonal groups) of low rank can be computed explicitly. We refer to  \cite[Section~2.2]{Em} for details. We have 
\begin{equation}
	\mathrm{GSpin}(V)(\Bbb{Q}) \cong \{ x\in B_2^{\times}\colon \mathrm{Nr}_{B_2/F}(x) \in \mathbb{Q}^{\times}\}. \nonumber
\end{equation}
Again we find that $\nu(x) = \mathrm{Nr}_{B_2/F}(x)$ and $\mathrm{Spin}(V) = B_2^1$.

\begin{remark}\label{rem:split_G}
One could also permit the case $F=\mathbb{Q}\oplus \mathbb{Q}$ and $B_2 = B\oplus B$ for a quaternion algebra $B$ over $\mathbb{Q}$ in the discussion above. In this case one would have
\begin{equation}
	\mathrm{GSpin}(V) \cong \{ (x,y) \in B^{\times}\times B^{\times} \colon \mathrm{Nr}_{B/\mathbb{Q}}(x)=\mathrm{Nr}_{B/\mathbb{Q}}(y)\}.\nonumber
\end{equation}
We have $\nu((x,y)) = \textrm{Nr}_{B/\mathbb{Q}}(x) = \textrm{Nr}_{B/\mathbb{Q}}(y)$. In particular, we have $\textrm{Spin}(V) = B^1\times B^1$, where $B^1\subseteq B$ denotes the elements with norm $1$. Even though we do not allow this case globally, it is relevant in the local setting.
\end{remark}

We recall the definition of $\mathbf{G}^{\flat}$ and obtain a canonical central isogeny 
\begin{equation}
	\rho : \mathbf{G} \rightarrow \mathbf{G}^{\flat}. \nonumber
\end{equation}
We will often identify $\Bbb{Q}_p$-points of $\mathbf{G}$ with their images under $\rho$. 
We define an (almost) maximal compact subgroup of $\mathbf{G}$ by setting $K = \rho^{-1}(K^{\flat})$. The local versions $K_{\infty}$ and $K_{\mathrm{f}}$ are defined analogously. We define the spaces
\begin{equation}
	X=\mathbf{G}(\mathbb{Q})\backslash \mathbf{G}(\mathbb{A}) \text{ and }X_K =\mathbf{G}(\mathbb{Q})\backslash \mathbf{G}(\mathbb{A})/K.\nonumber
\end{equation}
We normalize the Haar measure on $\mathbf{G}$ such that the corresponding measure on $X$, denoted by $\mu_X$, is a probability measure.

We check that the embedding $\iota : B_1\to B_2$ induces an embedding $\tilde{\iota} : W \to V$, $X \mapsto \sqrt{d} \iota(X)$,  preserving the quadratic forms. To do so we note that $X^{\tau}+X = \mathrm{Tr}_{B_1/\mathbb{Q}}(X)\cdot 1_{B_1}$, where we define the canonical involution $\tau$ on $B_1$ analogously to the one on $B_2$. Since $\iota$ is an embedding of $\mathbb{Q}$-algebras, we can compute
\begin{equation}
	(\sqrt{d}\iota(X))^{\sigma} = -\sqrt{d} \iota(X) = \sqrt{d} \iota(X^{\tau}) = (\sqrt{d} \iota(X))^{\tau}. \nonumber
\end{equation}
Thus, $\tilde{\iota}(W)\subseteq V$ and it is also easy to check that norms are preserved. We thus find that the embedding $\tilde{\iota} : W\to V$ upgrades to an embedding on the level of orthogonal groups. As before we write this as suggestively $\mathbf{H}\subseteq \mathbf{G}$. Note that similarly we have
\begin{equation}
	\textrm{GSpin}(W)\subseteq \textrm{GSpin}(V) \text{ and }\mathbf{H}'\subseteq \mathbf{G}'.\nonumber
\end{equation}

Given $m\in \mathbb{N}$ we define the compact open subgroup $K^{\flat}(m) = \prod_vK_v^{\flat}(m)$ via $K^{\flat}_{\infty}(m) = K^{\flat}_{\infty}$ and 
\begin{equation}
	K^{\flat}_p(m) = \begin{cases}
		\text{im}(1+ p^{v_p(m)}\mathcal{O}_p) \subseteq \mathbf{G}^{\flat}(\Bbb{Q}_p), &v_p(m) > 0,\\
		K^{\flat}_p, & v_p(m) = 0.
	\end{cases} 
\end{equation}
 These are principal congruence subgroups of $K^{\flat}$. Also put $K(m)= \rho^{-1}( K^{\flat}(m))$.

\section{Automorphic representations and Hecke operators}\label{sec3}

Note that we normalize the Haar measure $\mu_{\mathbf{H}}$ so that $\mathbf{H}(\mathbb{Q})\backslash \mathbf{H}(\mathbb{A})$ has mass $1$.  We write $L_{\mathrm{cusp}}^2(\mathbf{H}(\mathbb{Q})\backslash \mathbf{H}(\mathbb{A}))$ for the subspace of cuspidal functions. Let $\sigma = \otimes_v\sigma_v$ be a cuspidal automorphic representation of $\mathbf{H}$ and  write 
$V_{\sigma}\subseteq L_{\mathrm{cusp}}^2(\mathbf{H}(\mathbb{Q})\backslash \mathbf{H}(\mathbb{A}))$ for the corresponding space of cuspidal automorphic forms.  We can naturally view $\sigma$ as a (cuspidal automorphic) representation of $B_1^{\times}$ with trivial central character. Let $\sigma^{\mathrm{JL}} = \otimes_v \sigma_v^{\mathrm{JL}}$ be the cuspidal automorphic representation of $\mathrm{GL}_2(\mathbb{Q})$ obtained from $\sigma$ via the Jacquet--Langlands lift. 

We generally assume that $g_p$ is aligned. Given $\varpi\in V_{\sigma}$ and a prime power $p^k$ we define
\begin{equation}
		T_{p^k}^{\mathbf{H},g_p} \varpi(h) = \int_{\mathcal{O}_{g_p}(p^k)}\varpi(hx)d\mu_{\mathbf{H}(\mathbb{Q}_p)}'(x) \nonumber
\end{equation}
Here we choose the Haar measure $\mu_{\mathbf{H}(\mathbb{Q}_p)}'$ normalized to give volume $1$ to $U_{ g_p}$. Note that $T_{p^k}^{\mathbf{H},g_p}$ maps the space $V_{\sigma}^{U_{ g_v}}$ to itself. We can decompose
\begin{equation}
	\mathcal{O}_{g_p}(p^k) = \bigsqcup_{j} U_{ g_p}t_j U_{ g_p}
\end{equation}
into $U_{g_p}$-double cosets. Using this decomposition we also write
\begin{equation}
	T_{p^k}^{\mathbf{H},g_p} \varpi = \sum_j T_{U_{ g_p}t_j U_{ g_p}}^{\mathbf{H},g_p} \varpi, \nonumber
\end{equation} 
so that 
\begin{equation}
	T_{U_{ g_p}t_j U_{ g_p}}^{\mathbf{H},g_p} \varpi(h) = \sum_{i=1}^d \varpi(h\mathfrak{r}_{j,i}) \text{ for }U_{ g_p}t_j U_{ g_p} = \bigsqcup_{i=1}^{d}\mathfrak{r}_{j,i}U_{g_p} \nonumber
\end{equation}
and $d=\mathrm{deg}(U_{g_p}t_j U_{g_p})$. In all relevant cases the coset representatives $\mathfrak{r}_{j,i}$ can be computed explicitly.

Suppose that $\sigma_p^{\mathrm{JL}}$ is unramified and that $g_p$ is aligned. Then $\mathbf{H}(\mathbb{Q}_p)\cong \mathrm{PGL}_2(\mathbb{Q}_p)$ and $\sigma_p\cong \sigma_p^{\mathrm{JL}}$ with compatible isomorphisms. Furthermore, since $g_p$ is assumed to be aligned, $U_{ g_p}$ is $\mathbf{H}(\mathbb{Q}_p)$-conjugate to $\mathrm{PGL}_2(\mathbb{Z}_p)$. Thus, $\sigma_p^{U_{ g_p}}$ has dimension $1$ and we put
\begin{equation}
	T_{p^k}^{\mathbf{H},g_p} \varpi = \sqrt{p^k}\lambda_{\sigma}(p^k)\cdot \varpi, \text{ for all }\varpi\in V_{\sigma}^{U_{ g_p}}.\nonumber
\end{equation}
More generally, as long as $m\in \mathbb{N}$ is coprime to the level of $\sigma^{\mathrm{JL}}$ and $g_p$ is aligned for all $p\mid m$, we can construct convolution operators $T_{m}^{\mathbf{H},g}$, so that 
\begin{equation}
	T_{m}^{\mathbf{H},g} \varpi = \sqrt{m}\lambda_{\sigma}(m)\cdot \varpi\nonumber
\end{equation}
for $\varpi\in V_{\sigma}^{U_{ g}}$. These operators (and their eigenvalues) satisfy the usual Hecke relations. Note that we have normalized the eigenvalue equation to match the analytic normalization of the $L$-function. Of course, $T_m^{\mathbf{H},g}$ also acts on the trivial function $\mathbf{1}$ via
\begin{equation}
		T_{m}^{\mathbf{H},g} \mathbf{1} = \sigma_1(m)\cdot \mathbf{1} \text{ where }\sigma_1(m) = \sum_{d\mid m}d.\nonumber
\end{equation}

\medskip

Completely analogously   we equip $\mathbf{G}^{\flat}(\mathbb{Q})\backslash \mathbf{G}^{\flat}(\mathbb{A})$ with a probability measure coming from a suitably normalized Haar measure $\mu_{\mathbf{G}^{\flat}}$. For a cuspidal automorphic representation $\pi^{\flat}=\otimes_v\pi_v^{\flat}$ acting on the space
\begin{equation}
	V_{\pi^{\flat}}\subseteq L_{\mathrm{cusp}}^2(\mathbf{G}^{\flat}(\mathbb{Q})\backslash \mathbf{G}^{\flat}(\mathbb{A})) 
\end{equation}
 we define the Jacquet--Langlands lift $\pi^{\flat,\mathrm{JL}}$, which is a cuspidal automorphic representation of $\mathrm{GL}_2(F)$ with trivial central character.  

In the following we will only consider representations $\pi^{\flat}$ containing a non-trivial $K^{\flat}$-invariant vector. This vector is unique up to scaling and will typically be denoted by $\Psi^{\flat}\in V_{\pi^{\flat}}^{K^{\flat}}$.  We define Hecke operators similarly  as in the previous section. For  $t\in\mathbf{G}^{\flat}(\Bbb{Q}_p)$ and  $g \in \mathbf{G}^{\flat}(\Bbb{Q})\backslash \mathbf{G}^{\flat}(\Bbb{A})$ we define
\begin{equation}
	T_{K^{\flat}_pt K^{\flat}_p}^{\mathbf{G}^{\flat}} \Psi^{\flat}(g) = \sum_{i=1}^d \Psi^{\flat}(g\mathfrak{r}_{i}) \text{ for }K_p^{\flat}t K_p^{\flat} = \bigsqcup_{i=1}^{d}\mathfrak{r}_{i}K^{\flat}_p \label{eq:def_hecke_coset}
\end{equation}
and $d=\mathrm{deg}(K^{\flat}_pt K^{\flat}_p)$. Now let $\mathfrak{p}$ be a prime ideal of $\mathfrak{o}_F$ lying above $p$ and  consider $$\mathbb{O}_p(\mathfrak{p}^k) = \{ x\in \mathbb{O}_p\colon v_{\mathfrak{p}}(\mathrm{Nr}_{B_2/F}(x))=k, \, v_{\mathfrak{q}}(\mathrm{Nr}_{B_2/F}(x))=0, \mathfrak{p} \not= \mathfrak{q} \mid p\}.$$ 
Globally we let $\mathbb{O}(\mathfrak{p}^k)$ be $\mathbb{O}_p(\mathfrak{p}^k) \cdot \prod_{l\neq p}\mathbb{O}_l^{\times}$. 
This set is bi-$K_p^{\flat}$-invariant and we can decompose it in double cosets
\begin{equation}
	\mathbb{O}_p(\mathfrak{p}^k) = \bigsqcup_{j} K_p^{\flat}t_jK_p^{\flat}. \nonumber
\end{equation}
We define
\begin{equation}
	T_{\mathfrak{p}^k}^{\mathbf{G}^{\flat}} \Psi^{\flat} = \sum_j 	T_{K^{\flat}_pt_j K^{\flat}_p}^{\mathbf{G}^{\flat}} \Psi^{\flat}. \nonumber
\end{equation}
We extend this definition multiplicatively to define $T_{\mathfrak{a}}^{\mathbf{G}^{\flat}}$ for integral ideals $\mathfrak{a} \subseteq \mathfrak{o}_F$  in the obvious way. Since these operators map the one-dimensional space $V_{\pi^{\flat}}^{K^{\flat}}$ into itself, we find that $\Psi^{\flat}$ is an eigenvector. If $\mathfrak{a}$ is coprime to   $D_{B_2}$,  we write
\begin{equation}
	T_{\mathfrak{a}}^{\mathbf{G}^{\flat}} \Psi^{\flat} = \sqrt{\mathrm{Nr}(\mathfrak{a})}\lambda_{\pi^{\flat}}(\mathfrak{a})\cdot \Psi^{\flat}.\nonumber
\end{equation}
\medskip
 
Our goal is now to relate (cuspidal) automorphic representations on $\mathbf{G}$ and $\mathbf{G}^{\flat}$. This is a special case of the situation studied in \cite[Section~4]{HS} and we  recall the relevant parts of the construction. See also \cite[Section~6.4]{LM} for an illuminating discussion closer to our set-up. We temporarily define the group\footnote{In \cite[Section~7]{II} this group is denoted by $\tilde{G}_1$. Similar lifting arguments based on \cite[Section~4]{HS} can be found in loc. cit. and also in \cite{Em}.}
\begin{equation}
	\mathbf{G}^{\sharp} = \mathbb{G}_m\backslash \mathrm{Res}_{F/\mathbb{Q}} B_2^{\times}. \nonumber
\end{equation}
We have $\mathbf{G}\subseteq \mathbf{G}^{\sharp}$. Let $Z_{\mathbf{G}}$ denote the centre of $\mathbf{G}$ and note the cuspidal representations $\pi$ of $\mathbf{G}$ that we are considering have trivial central character $\omega_{\pi}=\mathrm{triv}$. We are now applying the results from \cite[Theorem~4.14]{HS} to extend $\pi$ to a cuspidal automorphic representation $\pi^{\sharp}$ of $\mathbf{G}^{\sharp}$. Note that we can freely choose the central character $\omega_{\pi^{\sharp}}$ of $\pi^{\sharp}$ in $[\omega_{\pi}]$, where we use the notation from \cite[p.22]{HS}. In particular we can make sure that $\omega_{\pi^{\sharp}}$ is trivial. Now we have the commutative diagram
\begin{center}
\begin{tikzcd}
	\mathbf{G} \arrow[d, "\rho" description] \arrow[r, hook] & \mathbf{G}^{\sharp} \arrow[d] \\
	\rho(\mathbf{G}) \arrow[r, hook]                         & \mathbf{G}^{\flat}                 
\end{tikzcd}
\end{center}
Since we have made sure that $\pi$ as well as $\pi^{\sharp}$ have trivial central character they factor through the vertical maps which allows us to define a cuspidal automorphic representation $\pi^{\flat}$ of $\mathbf{G}^{\flat}$ extending $\pi$. Note that we use $\pi$ for the representation on $\mathbf{G}$ and $\rho(\mathbf{G})$ interchangeably. Furthermore, we will not use the notation $\mathbf{G}^{\sharp}$ and $\pi^{\sharp}$ from now on.

Let us record some important properties of $\pi^{\flat}$ and its automorphic realisation $V_{\pi^{\flat}}$. Write
\begin{equation}
	\mathcal{J} =\rho( \mathbf{G}(\mathbb{A}))\mathbf{G}^{\flat}(\mathbb{Q})\backslash \mathbf{G}^{\flat}(\mathbb{A}) \nonumber
\end{equation}
and consider the finite set
\begin{equation}
	\mathfrak{X}(\pi^{\flat}) = \{\omega\in \mathrm{Hom}_{\mathrm{cont}}(\mathcal{J},\mathbb{C}^{\times})\colon \pi^{\flat}\otimes \omega\cong \pi^{\flat} \}.\nonumber
\end{equation}
Let $\omega\in \mathfrak{X}(\pi^{\flat})$, since $\mathbf{G}^{\flat}$ has multiplicity one, the map $f(x)\mapsto \omega(x)f(x)$ preserves the space $V_{\pi^{\flat}}$. We define $V_{\pi^{\flat}}^1$ to be the space on which this action is trivial. If $V_{\pi}\subseteq L_{\mathrm{cusp}}^2(X)$ denotes the space of $\pi$, then our construction of $\pi^{\flat}$ ensures that
\begin{equation}
	V_{\pi} \subseteq \{ \Psi^{\flat} \circ \rho\colon \Psi^{\flat}\in V_{\pi^{\flat}}^1\}.\label{eq:relation}
\end{equation}
This is a consequence of the statement of \cite[Theorem~4.14]{HS} tracked through our construction of $\pi^{\flat}$. In the context where $\pi$ and $\pi^{\flat}$ appear simultaneously we will always assume that they satisfy \eqref{eq:relation}. Furthermore, given $\Psi\in V_{\pi}$ we will put $\Psi^{\flat}\in V_{\pi^{\flat}}^1$ such that $\Psi^{\flat}\vert_{\mathbf{G}(\mathbb{A})}=\Psi$. If $\Psi$ is a pure tensor,  we can assume that also $\Psi^{\flat}$ is a pure tensor.

Combining \cite[Remark~4.10]{HS} with our  construction and our measure normalizations we find that
\begin{equation}
	\Vert \Psi\Vert_X^2 = \sharp X(\pi^{\flat})\cdot \Vert \Psi^{\flat} \Vert_{\mathbf{G}^{\flat}(\mathbb{Q})\backslash \mathbf{G}^{\flat}(\mathbb{A})}^2.\nonumber
\end{equation}
We will also record the following local version of this. If we take pure tensors $\Psi_1,\Psi_2\in V_{\pi}$ then 
\begin{equation}
	\frac{\langle \Psi_{1,v},\Psi_{2,v}\rangle_{\pi_v}}{\Vert \Psi_{1,v}\Vert_{\pi_v}\Vert \Psi_{2,v}\Vert_{\pi_v}} = \frac{\langle \Psi_{1,v}^{\flat},\Psi_{2,v}^{\flat}\rangle_{\pi_v^{\flat}}}{\Vert \Psi_{1,v}^{\flat}\Vert_{\pi_v^{\flat}}\Vert \Psi_{2,v}^{\flat}\Vert_{\pi_v^{\flat}}},\nonumber
\end{equation}
for any choice of $\pi_v$ (resp.\ $\pi_v^{\flat}$) invariant inner product $\langle \cdot,\cdot\rangle_{\pi_v}$ (resp.\ $\langle \cdot,\cdot\rangle_{\pi_v^{\flat}}$) at a place $v$ of $\mathbb{Q}$.

Let's take a look at Hecke operators. For $t\in \mathbf{G}(\mathbb{Q}_p)$, we can define $T_{K_ptK_p}^{\mathbf{G}}$ as in \eqref{eq:def_hecke_coset} (by removing all the superscripts $\flat$). One checks that 
\begin{equation}
	\mathrm{deg}(K_ptK_p) = \mathrm{deg}(K_p^{\flat}tK_p^{\flat}) \nonumber
\end{equation}
in this case. We conclude with the following observation.

\begin{lemma}\label{lem1}
Let $\pi$ be a cuspidal automorphic representation and let $0\neq \Psi\in V_{\pi}^K$. Then for a finite index subgroup $\tilde{K}^{\flat}\subseteq K^{\flat}$ differing from $K^{\flat}$ only at the place $2$ we can arrange that $\Psi^{\flat}\in V_{\pi^{\flat}}^{\tilde{K}^{\flat}}$. Furthermore, $\pi^{\flat}_2$ is equivalent to a quadratic twist of a $K_2^{\flat}$-spherical representation. In particular,\footnote{Here and in the following, $ \Psi^{\flat}|_{\mathbf{G}(\Bbb{A})}$ is understood as  $\Psi^{\flat} \circ \rho$.}
\begin{equation}
	T_{K_ptK_p}^{\mathbf{G}}\Psi = T_{K_p^{\flat}tK_p^{\flat}}^{\mathbf{G}^{\flat}}\Psi^{\flat}|_{\mathbf{G}(\Bbb{A})},\nonumber
\end{equation} 
for $t\in \mathbf{G}(\mathbb{Q}_p)$ and $p$ odd. Furthermore, $\sharp \mathfrak{X}(\pi^{\flat})=1$.
\end{lemma}
\begin{proof}
We start with any $\tilde{\pi}^{\flat}$ satisfying \eqref{eq:relation}. Let $S$ denote the (finite) set of places (of $\mathbb{Q}$) where $\tilde{\pi}^{\flat}_p$ possesses no non-trivial $K_p^{\flat}$-invariant vector. Since $\tilde{\pi}^{\flat}_p$ extends $\pi_p$, we find a spherical representation $\pi_p^{\flat}$ and a quadratic ramified character $\xi_p\colon F_p^{\times}\to S^1$ with $\xi_p\vert_{\mathbb{Q}_p^{\times}}=1$ such that $\tilde{\pi}_p^{\flat} \cong \xi_p\otimes \pi_p^{\flat}$.

We claim that one can construct a global Hecke character $\xi'$ over $F$ such that the following holds:
\begin{enumerate}
	\item $\xi'$ is quadratic and trivial on $\mathbb{A}_{\mathbb{Q}}^{\times}$;
	\item $\xi'$ is unramified outside of $S\cup \{2\}$; and
	\item The local component $\xi_p'$ of $\xi'$ at $p\in S\setminus \{2\}$ agrees with $\xi_p$ on units.
\end{enumerate}
With this at hand we can put $\pi^{\flat} = \xi'\otimes \tilde{\pi}^{\flat}$. We note that since $\xi'$ is quadratic $\pi^{\flat}$ has trivial central character. Furthermore, by construction $\pi_v^{\flat}$ has a $K_v^{\flat}$-invariant vector for all places $v\neq 2$ and at $2$ it has the described shape. Let $\tilde{K}_2^{\flat}$ be a suitable open compact subgroup which leaves $\xi_2'({\rm Nr}_{B_2/F}(\cdot))\cdot \tilde{\Psi}_2^{\flat}$ invariant. Define $\tilde{K}^{\flat} = \tilde{K}_2^{\flat}\cdot \prod_{v\neq 2} K_v^{\flat}$. This forces $V_{\pi^{\flat}}^{\tilde{K}^{\flat}}\neq \{0\}$. Finally, if $\tilde{\Psi}^{\flat}\in V_{\tilde{\pi}^{\flat}}$, then $\Psi^{\flat} = \xi'({\rm Nr}_{B_2/F}(\cdot))\cdot \tilde{\Psi}^{\flat} \in V_{\pi^{\flat}}$ and
\begin{equation}
	\Psi^{\flat}\vert_{\mathbf{G}(\mathbb{A})} = \tilde{\Psi}^{\flat}\vert_{\mathbf{G}(\mathbb{A})}, \nonumber
\end{equation}
since $\xi'$ is trivial on $\mathbb{A}_{\mathbb{Q}}^{\times}$.
	
It remains to be seen that we can construct such a $\xi'$. Note that if $p\in S$ is odd, then it must be unramified in $F$. This is because there exists no ramified character with the desired properties if $F_{\mathfrak{p}}/\mathbb{Q}_p$ is ramified (and $p$ is odd). If $p\in S$ is split, then we find that $\xi_p = \tilde{\xi}_p\otimes \tilde{\xi}_p$ for a ramified quadratic character $\tilde{\xi}\colon \mathbb{Q}_p^{\times}\to \mathbb{C}^{\times}$. Finally, if $p\in S$ is odd and inert, then there is a ramified quadratic character $\tilde{\xi}_p\colon \mathbb{Q}_p^{\times}\to \mathbb{C}^{\times}$ such that $\xi_p^{-1}\cdot \tilde{\xi_p}\circ \mathrm{Nr}_{F_{\mathfrak{p}}/\mathbb{Q}_p}$ is unramified. We return to the construction of $\xi'$. Denote by $F' = \mathbb{Q}(\sqrt{d})$, where $d=\prod_{2\neq p\in S}p$ and let $\chi_{F'}$ denote the quadratic character associated with $F'$. Put $\xi' = \chi_{F'}\circ \mathrm{Nr}_{F/\mathbb{Q}}$. One checks that this construction has the desired properties.

Finally, the identity involving the Hecke operator is straightforward and $\sharp \mathfrak{X}(\pi^{\flat})=1$ follows from a slight extension of \cite[Corollary~4.10]{HS}.
\end{proof}

\begin{remark}
Note that our statement in Lemma~\ref{lem1} allows possible ramification of $\pi^{\flat}$ at $2$. We would expect that one can strengthen the result and arrange that $\pi_2^{\flat}$ is also unramified. 
Since for our applications the possible ramification at $2$ is irrelevant, we   kept this rather soft argument as it is.
\end{remark}

\section{Asai $L$-functions}

We recall  the   Asai lift  associated to $\pi^{\flat}$, which was introduced in \cite{As}.  This is an (isobaric) automorphic representation of $\mathrm{GL}_4(\mathbb{Q})$, which we denote by $\mathrm{As}(\pi^{\flat})$. We refer to \cite[Theorem~6.7]{Kr1} for the existence of this lift. We record the following structural result. 

\begin{lemma}\label{lm:cuspiudal}
Suppose that $\pi^{\flat}$ contains a non-trivial $K^{\flat}$-invariant vector. Then $\mathrm{As}(\pi^{\flat})$ is cuspidal unless we are in a base change situation: there is a cuspidal automorphic representation $\tau$ of $\mathrm{GL}_2(\mathbb{Q})$ and a Hecke character $\psi$ of $F$ such that 
\begin{equation}
	\pi^{\flat, \mathrm{JL}} = \psi\otimes \mathrm{BC}_{F/\mathbb{Q}}(\tau).\nonumber
\end{equation}
\end{lemma}
\begin{proof}
By construction we have $\mathrm{As}(\pi^{\flat}) = \mathrm{As}(\pi^{\flat,\mathrm{JL}})$. We recall that our assumption implies that $\pi^{\flat,\mathrm{JL}}$ has conductor $D_{B_2}$, which is squarefree. In particular, $\pi^{\flat,\mathrm{JL}}$ is non-dihedral. This allows us to apply \cite[Theorem B (a)]{Kr}. We find that $\mathrm{As}(\pi^{\flat})$ is non-cuspidal if and only if there is a Hecke character $\xi$ of $F$ such that 
\begin{equation}
	(\pi^{\flat,\mathrm{JL}})^{\sigma} \cong \xi \otimes \pi^{\flat, \mathrm{JL}}.\nonumber
\end{equation}
By comparing levels and central characters on both sides of this formula we find that $\xi$ must be unramified at all finite places and quadratic.\footnote{Note that, since we are working over $F$, such a character can exist.} We   apply \cite[Theorem~2]{LR}. Note that, since the restriction of $\xi$ to $\mathbb{A}_{\mathbb{Q}}^{\times}$ is necessarily trivial, we only encounter part (a) of \cite[Theorem~2]{LR}. Thus there is a cuspidal automorphic representation $\tau$ of $\mathrm{GL}_2(\mathbb{Q})$ and a Hecke character $\psi$ of $F$ with $\psi^{\sigma-1}=\xi$, such that 
	$\pi^{\flat, \mathrm{JL}} = \psi\otimes \mathrm{BC}_{F/\mathbb{Q}}(\tau)$ as claimed. 
\end{proof}

Up to finitely many Euler factors, the corresponding $L$-function 
\begin{equation}
	L(s,\mathrm{As}(\pi^{\flat})) = \sum_m \lambda_{\pi^{\flat}}^{\mathrm{As}}(m)m^{-s},
\end{equation}
say,  is given by 
\begin{equation}
	\zeta(2s)\cdot \sum_{m=1}^{\infty} \lambda_{\pi^{\flat}}((m))m^{-s} 
	. \nonumber
\end{equation}
If we write $\mathfrak{c}(\pi^{\flat})$ for the conductor of $\pi^{\flat}$, we find that
\begin{equation}
	\lambda_{\pi^{\flat}}^{\mathrm{As}}(p^k) = \sum_{j=0}^{\lfloor k/2\rfloor} \lambda_{\pi^{\flat}}(p^{k-2j}\mathfrak{o}_F), \label{eq:formula_asai_coeff}
\end{equation}
for $p\nmid \mathrm{Nr}(\mathfrak{c}(\pi^{\flat}))$. We record the following properties of the Asai $L$-function for our application below.

\begin{lemma}\label{lm:Asai_conductor}
Let $\pi^{\flat}$ be a cuspidal automorphic representation of $\mathbf{G}^{\flat}$ such that 
$V_{\pi^{\flat}}^{K^{\flat}}$ is nontrivial for $\pi^{\flat}$. Then the level of $\mathrm{As}(\pi^{\flat})$ is $D_F\cdot \mathrm{Nr}_{F/\mathbb{Q}}\mathfrak{d}_{B_2}$.
Furthermore, let $g$ be aligned and suppose that $\sigma$ is a cuspidal automorphic representation for $\mathbf{H}$ with $\{0\}\neq V_{\sigma}^{U_g}$. Then the level of $\mathrm{As}(\pi^{\flat})\times \sigma^{\mathrm{JL}}$ is $$D_{B_1}^4D_F^2\sqrt{\mathrm{Nr}(\mathfrak{d}_{B_2})} \asymp_{F,B_2} D^4_{B_1},$$ where we have used our standing assumption that $(D_F,D_{B_1})=1$.  Furthermore, $\mathrm{As}(\pi^{\flat})\times \sigma^{\mathrm{JL}}$ is self-dual and the global root number of $L(s,\mathrm{As}(\pi^{\flat})\times \sigma^{\mathrm{JL}})$ is given by
\begin{equation}
	\eta = (-1)^r\cdot  \prod_{\substack{p\mid D_{B_1},\\ p \text{ split in }F}}\eta_{\sigma,p}\eta_{\pi,\mathfrak{p}_1}\eta_{\pi,\mathfrak{p}_2},\nonumber
\end{equation}
where $r = \#\{p \mid D_{B_1} : p \text{ inert  in } F\}$   and $\eta_{\pi,v}=\epsilon(\frac{1}{2},\pi^{\flat,\mathrm{JL}}_v,\psi_v)$ and $\eta_{\sigma,p}=\epsilon(\frac{1}{2},\sigma^{\mathrm{JL}}_p,\psi_p)$ are respective local root numbers.
\end{lemma}
\begin{proof}
We recall that the conductor of $\pi^{\flat,\mathrm{JL}}$ is the ideal generated by $D_{B_2}$. We start by computing the local constituents of $\mathrm{As}(\pi^{\flat})$ case by case.

First, suppose that $p\mathfrak{o}_F=\mathfrak{p}_1 \mathfrak{p}_2$ is split in $F$. Then we have $\pi_p^{\flat} = \pi_{\mathfrak{p}_1}^{\flat}\otimes \pi_{\mathfrak{p}_2}^{\flat}$. Then $\pi_{\mathfrak{p}_1}^{\flat,\mathrm{JL}}$ and $\pi_{\mathfrak{p}_2}^{\flat,\mathrm{JL}}$ are representations of $\mathrm{GL}_2(\mathbb{Q}_p)$ with trivial central character. For $i=1,2$ let $\rho_i = \mathrm{LLC}(\pi_{\mathfrak{p}_i}^{\flat,\mathrm{JL}})$ denote the Weil--Deligne representation obtained from $\pi_{\mathfrak{p}_i}^{\flat,\mathrm{JL}}$ with the local Langlands correspondence. We have 
\begin{equation}
	\mathrm{As}(\pi^{\flat})_p = \mathrm{LLC}^{-1}(\rho_1\otimes \rho_2).\nonumber
\end{equation}
We have to consider two subcases:
\begin{itemize}
	\item If $p\nmid D_{B_1}$, then $\pi_{p}^{\flat} \cong \pi_p^{\flat,\mathrm{JL}}$ is unramified and we have $\pi_{\mathfrak{p}_i} = \chi_i\boxplus \chi_i^{-1}$ for unramified (quasi)-characters $\chi_i\colon \mathbb{Q}_p^{\times}\to \mathbb{C}^{\times}$. In this case we simply obtain
	\begin{equation}
		\mathrm{As}(\pi^{\flat})_p  \cong \chi_1\chi_2\boxplus \chi_1\chi_2^{-1} \boxplus \chi_1^{-1}\chi_2 \boxplus \chi_1^{-1}\chi_2^{-1}.\nonumber
	\end{equation}
	This representation is unramified and its local $L$-factor is as in \cite[Lemma~3.3.1]{Kr}, which is consistent with \eqref{eq:formula_asai_coeff}.
	\item If $p\mid D_{B_1}$, then   there must be unramified quadratic characters $\xi_i\colon \mathbb{Q}_p^{\times}\to \mathbb{C}^{\times}$ such that $\pi_{\mathfrak{p}_i}^{\flat} = \xi_i\circ\mathrm{Nr}$. We thus find that  $\pi_{\mathfrak{p}_i}^{\flat,\mathrm{JL}} = \xi_i\otimes \mathrm{St}_2$. Furthermore, $\rho_i = \xi_i\vert\cdot\vert^{-\frac{1}{2}}\otimes \mathrm{Sp}_2$. Here we use the notation from the proof of \cite[Proposition~3]{BC} and write $\mathrm{Sp}_m$ for the $m$-dimensional special representation of the Weil--Deligne group. As in loc.\ cit.\ we compute that
	\begin{equation}
		\rho_1\otimes \rho_2 = \xi_1\xi_2\oplus (\xi_1\xi_2\vert \cdot \vert^{-1}\otimes \mathrm{Sp}_3)
	\end{equation}
	Inverting the Local Langlands Correspondence yields 
	\begin{equation}
		\mathrm{As}(\pi^{\flat})_p  \cong \xi_1\xi_2\boxplus \xi_1\xi_2\otimes \mathrm{St}_3. \nonumber
	\end{equation}
	This representation has conductor $p^2\mathbb{Z}_p$.
\end{itemize}

Next, we consider the case $p\mathfrak{o}_F=\mathfrak{p}^{e_p}$. Here we have $\pi_p^{\flat} = \pi_{\mathfrak{p}}^{\flat}$. Note that $\mathfrak{p}\nmid D_{B_2}$ so that $\pi_{\mathfrak{p}}^{\flat}\cong \pi_{\mathfrak{p}}^{\flat,\mathrm{JL}}$ is an unramified representation of $\mathrm{GL}_2(F_{\mathfrak{p}})$ with trivial central character. Thus, we have $ \pi_{\mathfrak{p}}^{\flat,\mathrm{JL}}\cong \chi\boxplus \chi^{-1}$ for an unramified quasi-character $\chi\colon F_{\mathfrak{p}^{\times}}\to \mathbb{C}^{\times}$. Let $\rho_{\chi}\colon W_{F_{\mathfrak{p}}}\to \mathbb{C}^{\times}$ denote the one dimensional Weil--Deligne representation associated to $\chi$ via class field theory. Then 
\begin{equation}
	\rho = \rho_{\chi} \oplus \rho_{\chi}^{-1} = \mathrm{LLC}(\pi_{\mathfrak{p}}^{\flat,\mathrm{JL}}).\nonumber
\end{equation}
By the decomposition rule, see for example \cite[Section~2.2]{HL}, we have
\begin{equation}
	\mathrm{As}(\pi^{\flat})_p = \mathrm{LLC}^{-1} (\rho_{\chi}\circ \mathrm{Ver}_{W_{\mathbb{Q}_p}/W_{F_{\mathfrak{p}}}}\oplus \rho_{\chi}^{-1}\circ \mathrm{Ver}_{W_{\mathbb{Q}_p}/W_{F_{\mathfrak{p}}}} \oplus \mathrm{Ind}_{F_{\mathfrak{p}}}^{\mathbb{Q}_p}(\rho_{\chi}(\rho_{\chi}^{-1})^{\sigma})).\nonumber 
\end{equation} 
Here we note that in the case of one-dimensional Weil--Deligne representations the tensor induction is nothing but composition with $\mathrm{Ver}_{W_{\mathbb{Q}_p}/W_{F_{\mathfrak{p}}}}$. Now everything can be computed explicitly. First, note that $\mathrm{LLC}^{-1}(\rho_{\chi}\circ \mathrm{Ver}_{W_{\mathbb{Q}_p}/W_{F_{\mathfrak{p}}}}) = \chi\vert_{\mathbb{Q}_p^{\times}}$. Since $\chi$ is unramified we also have
\begin{equation}
	\mathrm{Ind}_{F_{\mathfrak{p}}}^{\mathbb{Q}_p}(\rho_{\chi}(\rho_{\chi}^{-1})^{\sigma}) = \mathrm{Ind}_{F_{\mathfrak{p}}}^{\mathbb{Q}_p}(1) = 1 \oplus \rho_{F_{\mathfrak{p}}/\mathbb{Q}_p},
\end{equation}
where $\rho_{F_{\mathfrak{p}}/\mathbb{Q}_p}$ corresponds to the quadratic character $\chi_{F_{\mathfrak{p}}/\mathbb{Q}_p}$ of the quadratic extension $F_{\mathfrak{p}}/\Bbb{Q}_p$. We thus find that
\begin{equation}
	\mathrm{As}(\pi^{\flat})_p =  \chi\vert_{\mathbb{Q}_p^{\times}} \boxplus \chi\vert_{\mathbb{Q}_p^{\times}}^{-1}\boxplus 1 \boxplus \chi_{F_{\mathfrak{p}}/\mathbb{Q}_p}.\nonumber
\end{equation}
We conclude that $\mathrm{As}(\pi^{\flat})_p$ has conductor $D_F\cdot \mathbb{Z}_p$. Its local $L$-factor agrees with the one computed in \cite[Lemma~3.3.1]{Kr}, which in turn is consistent with \eqref{eq:formula_asai_coeff}.

Combining the local conductors leads to the desired level of $\mathrm{As}(\pi^{\flat})$. We continue our local computations in order to determine the level of $\mathrm{As}(\pi^{\flat}) \otimes \sigma^{\mathrm{JL}}$. Again we consider two cases. First, if $p\nmid D_{B_1}$, then  we have $\sigma_p \cong \sigma_p^{\mathrm{JL}}$ is a representation of $\mathrm{GL}_2(\mathbb{Q}_p)$ with trivial central character. Furthermore, since $g_p$ is aligned it is unramified and can be written as $\sigma_p^{\mathrm{JL}} \cong \eta\boxplus \eta^{-1}$. Using the computations above we find that $\mathrm{As}(\pi^{\flat})_P\times \sigma_p^{\mathrm{JL}}$ is isomorphic to 
\begin{equation}
		\eta \chi_1\chi_2\boxplus \eta \chi_1\chi_2^{-1}\boxplus \eta \chi_1^{-1}\chi_2\boxplus \eta \chi_1^{-1}\chi_2^{-1}\boxplus \eta^{-1} \chi_1\chi_2\boxplus \eta^{-1} \chi_1\chi_2^{-1}\boxplus \eta^{-1} \chi_1^{-1}\chi_2\boxplus \eta^{-1} \chi_1^{-1}\chi_2^{-1} \nonumber
\end{equation}
if $p$ is split and to
\begin{equation}
	\eta\chi\vert_{\mathbb{Q}_p^{\times}} \boxplus \eta\chi\vert_{\mathbb{Q}_p^{\times}}^{-1}\boxplus \eta \boxplus \eta\chi_{F_{\mathfrak{p}}/\mathbb{Q}_p} \boxplus \eta^{-1}\chi\vert_{\mathbb{Q}_p^{\times}} \boxplus \eta^{-1}\chi\vert_{\mathbb{Q}_p^{\times}}^{-1}\boxplus \eta^{-1} \boxplus \eta^{-1}\chi_{F_{\mathfrak{p}}/\mathbb{Q}_p} \nonumber
\end{equation}
if $p$ is non-split. In particular, we read off that the conductor of $\mathrm{As}(\pi^{\flat})\times \sigma_p^{\mathrm{JL}}$ is $D_F^2\mathbb{Z}_p$. We can also compute the local root number (with respect to  the standard additive character $\psi_p$ on $\mathbb{Q}_p$) as 
\begin{equation}
	\epsilon\Big(\frac{1}{2}, \mathrm{As}(\pi^{\flat})_p\times \sigma_p^{\mathrm{JL}},\psi_p\Big) = \chi_{F_{\mathfrak{p}}/\mathbb{Q}_p}(-1).\nonumber
\end{equation}
Finally, we turn towards the interesting case where $p\mid D_{B_1}$. In this case we must have $\sigma_p=\eta\circ\mathrm{Nr}_{B_1}$ for an unramified quadratic character $\eta\colon \mathbb{Q}_p^{\times}\to\mathbb{C}^{\times}$. Again we find that $\sigma_p^{\mathrm{JL}}=\eta\otimes \mathrm{St}_2$. We carry out the remaining computations in two separate cases:
\begin{itemize}
	\item If $p$ is non-split, then using the computations for $\mathrm{As}(\pi^{\flat})_p$ and the corresponding notation from above yields that $\mathrm{As}(\pi^{\flat})_p\times \sigma_p^{\mathrm{JL}}$ is isomorphic to 
	\begin{equation}
		\eta\chi\vert_{\mathbb{Q}_p^{\times}}\mathrm{St}_2 \boxplus \eta\chi\vert_{\mathbb{Q}_p^{\times}}^{-1} \mathrm{St}_2\boxplus \eta \mathrm{St}_2 \boxplus \chi_{F_{\mathfrak{p}}/\mathbb{Q}_p}\eta \mathrm{St}_2.\nonumber
	\end{equation}
	The conductor is thus given by $D_{B_1}^{4}\mathbb{Z}_p$, because $\mathfrak{p}$ is unramified by assumption. A short computation also reveals that
	\begin{equation}
		\epsilon\Big(\frac{1}{2}, \mathrm{As}(\pi^{\flat})_p\times \sigma_p^{\mathrm{JL}},\psi_p\Big) = -1.\nonumber
	\end{equation} 
	\item If $p$ is split, then we are in the most interesting situation. Here we find that $\mathrm{As}(\pi^{\flat})_p\times \sigma_p^{\mathrm{JL}}$ is isomorphic to 
	\begin{equation}
		\eta \xi_1\xi_2 \mathrm{St}_2 \boxplus \eta\xi_1\xi_2\otimes \mathrm{St}_3\otimes \mathrm{St}_2 = 	\eta \xi_1\xi_2\otimes (\mathrm{St}_2\boxplus \mathrm{St}_2 \boxplus \mathrm{St}_4) \nonumber
	\end{equation}
	Here we have computed $\mathrm{St}_2\otimes \mathrm{St}_3$ on the Weil--Deligne side extending the computation from \cite[Section~2]{BC}. We conclude that the conductor is $D_{B_1}^{5}\mathbb{Z}_p$. One further computes that
	\begin{equation}
		\epsilon\Big(\frac{1}{2}, \mathrm{As}(\pi^{\flat})_p\times \sigma_p^{\mathrm{JL}},\psi_p\Big) = \epsilon\Big(\frac{1}{2},\sigma_p^{\mathrm{JL}},\psi_p\Big)\epsilon\Big(\frac{1}{2},\pi_{\mathfrak{p}_1}^{\flat,\mathrm{JL}},\psi_p\Big)\epsilon\Big(\frac{1}{2},\pi_{\mathfrak{p}_2}^{\flat,\mathrm{JL}},\psi_p\Big).
	\end{equation}
\end{itemize}

Combining everything gives the total level of $\mathrm{As}(\pi^{\flat}) \times \sigma^{\mathrm{JL}}$ as recorded in the statement.

The archimedean root number is easy to compute following the arguments above. We thus obtain the global root number identity by combining the local computations multiplicatively.
\end{proof}


\begin{lemma}\label{twoAsai}
Let $F_1, F_2$ be two distinct  quadratic fields with corresponding quadratic characters $\eta_1$, $\eta_2$ and define $\mathbf{G}^{\flat}_1$, $\mathbf{G}^{\flat}_2$ correspondingly. For $i = 1, 2$ let $\pi_i^{\flat}$ be a cuspidal automorphic representation of $\mathbf{G}^{\flat}_i$ such that $V_{\pi_i^{\flat}}^{K_i^{\flat}}$ is non-trivial. Then 
\begin{equation}
	\mathrm{BC}_{F_1F_2/\mathbb{Q}}(\mathrm{As}(\pi_1^{\flat}))  \not\cong \mathrm{BC}_{F_1F_2/\mathbb{Q}}(\mathrm{As}(\pi_2^{\flat})) \label{not_cong}	
\end{equation}
unless there exists a cuspidal automorphic representation $\tau$ of ${\rm GL}_2(\Bbb{Q})$  and Hecke characters $\psi_1, \psi_2$ of $F_1, F_2$ respectively such that
$$\pi_i^{\flat, \mathrm{JL}}  = \psi_i \otimes \mathrm{BC}_{F_i/\Bbb{Q}}(\tau)$$
for $i = 1, 2$. In other words, the two Asai lifts are distinct when restricted to primes split in both $F_1, F_2$ unless they come from the same base change up to a character twist. In this case we have $ \lambda_{\pi_i^{\flat}}^{\mathrm{As}}(p)  = \pm(\lambda_{\text{{\rm Ad }} \tau}(p) + \eta_i(p))$ (where $\pm$ is independent of $i$) for all unramified primes and in particular
$$\big|\lambda_{\pi_1^{\flat}}^{\mathrm{As}}(p) - \lambda_{\pi_2^{\flat}}^{\mathrm{As}}(p) \big| = 2$$
for a positive proportion of primes $p$.
\end{lemma}

\begin{proof}
Note that \eqref{not_cong} is equivalent to
$$\mathrm{As}(\pi_1^{\flat}) \otimes (\mathbf{1} \boxplus \eta_1)  \otimes (\mathbf{1} \boxplus \eta_2) \not\cong \mathrm{As}(\pi_2^{\flat}) \otimes (\mathbf{1} \boxplus \eta_1)  \otimes (\mathbf{1} \boxplus \eta_2).$$
If we assume that both $\mathrm{As}(\pi_1^{\flat})$ and $\mathrm{As}(\pi_2^{\flat})$ are cuspidal, then this reduces to 
\begin{equation}
	\mathrm{As}(\pi_1^{\flat}) \not\cong \eta \otimes \mathrm{As}(\pi_2^{\flat}) \text{ for }\eta\in \{1,\eta_1,\eta_2,\eta_1\eta_2\}.\nonumber
\end{equation}
The latter can be checked by comparing central characters, using the local computations of the previous lemma. 

Next consider the case where, say, $\mathrm{As}(\pi_1^{\flat})$ is non-cuspidal. By Lemma~\ref{lm:cuspiudal} there is a Hecke-character $\psi_1$ and a cuspidal automorphic representation of $\mathrm{GL}_2(\mathbb{Q})$ such that $\pi^{\flat,\mathrm{JL}}_1=\psi_1\otimes \mathrm{BC}_{F_1/\mathbb{Q}}(\tau_1)$. If $\mathrm{As}(\pi_2^{\flat})$ is cuspidal, then the two sides of \eqref{not_cong} are isobaric automorphic representations with different block structure. Thus, as claimed, they cannot be equivalent. We can thus further assume that $\pi^{\flat,\mathrm{JL}}_2=\psi_2\otimes \mathrm{BC}_{F_2/\mathbb{Q}}(\tau_2)$, for a Hecke character $\psi_2$ and a cuspidal automorphic representation $\tau_2$ for $\mathrm{GL}_2(\mathbb{Q})$. If $\tau_1$ and $\tau_2$ are not twist equivalent, then \eqref{not_cong} also holds. 

The last case to consider is when $\tau_1$ and $\tau_2$ are twist equivalent. After absorbing relevant twists into $\psi_1$, we can assume without loss of generality that $\tau=\tau_1=\tau_2$. 
We thus have
\begin{equation}
	\mathrm{As}(\pi_i^{\flat}) =  \psi_i\vert_{\mathbb{A}_{\mathbb{Q}}^{\times}}\otimes(\mathrm{sym}^2(\tau)\boxplus \omega_{\tau}\eta_i) = \chi_i \otimes (\text{Ad}(\tau) \boxplus \eta_i) \nonumber
\end{equation}
with $\chi_i = \psi_i\vert_{\mathbb{A}_{\mathbb{Q}}^{\times}} \omega_{\tau}$. As $\pi_i^{\flat, {\rm JL}}$ has trivial central character, the character $\chi_i$ is quadratic. Using the local computation of the previous lemma, it is easily seen that $\chi_1 = \chi_2$. 
The properties of $\lambda_{\pi_1^{\flat}}^{\mathrm{As}}(p)$ and $\lambda_{\pi_2^{\flat}}^{\mathrm{As}}(p)$ can be easily deduced from this expression.
\end{proof}

\begin{remark}
If we assume that $(D_{F_1}, D_{F_2})=1$, then $\mathrm{As}(\pi_1^{\flat}) \not\cong \eta \otimes \mathrm{As}(\pi_2^{\flat})$ follows directly from our computation of the conductor of $\mathrm{As}(\pi_i^{\flat})$ in Lemma~\ref{lm:Asai_conductor} and \cite[Theorem~4]{RY}.
\end{remark}


Finally, recall that the representation $\pi^{\flat}$ constructed in Lemma \ref{lem1} allows that $\pi^{\flat}_2$ arises as a quadratic twist of a $K_2^{\flat}$-spherical representation. Since the twisting character is trivial on $\mathbb{Q}_2^{\times}$, it does not effect the local Asai lift at $2$. Thus, if we understand the local root numbers $\eta_{\pi,v}$ for $v\mid 2$ as well as the local Hecke eigenvalues with respect to the underlying spherical representation, then the local Asai and adjoint $L$-factors and the relevant $\mathbf{G}(\mathbb{Q}_2)$-matrix coefficients remain unchanged.

\section{Period formulae and $L$-functions}

\begin{prop}[Ichino-Ikeda formula]
Let $\pi$ and $\sigma$ be cuspidal automorphic representations of $\mathbf{G}$ and $\mathbf{H}$ respectively, where $\pi$ has trivial central character. For non-zero, $L^2$-normalized vectors $\Psi = \otimes_v \Psi_v\in \pi$ and $\varpi=\otimes_v\varpi_v\in \sigma$ and a sufficiently large finite set of places $S$ containing all archimedean places we have
\begin{multline}
	\Big\vert \int_{\mathbf{H}(\mathbb{Q})\backslash \mathbf{H}(\mathbb{A})} \Psi(h)\overline{\varpi(h)}dh\Big\vert^2 = \frac{\zeta_F^S(2)}{2\zeta_{\mathbb{Q}}(2)\sharp \mathfrak{X}(\pi^{\flat}) D_{B_1}} \cdot \frac{L^S(\frac{1}{2}, \mathrm{As}(\pi^{\flat})\times \sigma^{\mathrm{JL}})}{L^S(1,\pi^{\flat,\mathrm{JL}},\mathrm{Ad})L^S(1,\sigma^{\mathrm{JL}},\mathrm{Ad})} \\ \cdot \prod_{v\in S}\int_{\mathbf{H}(\mathbb{Q}_v)}\frac{\langle \pi_v(h_v)\Psi_v,\Psi_v\rangle_{\pi_v}}{\Vert \Psi_v\Vert_{\pi_v}^2}\cdot \frac{\overline{\langle \sigma_v(h_v)\varpi_v,\varpi_v\rangle_{\sigma_v}}}{\Vert \varpi_v\Vert_{\sigma_v}^2}dh_v.\nonumber
\end{multline} 
Here $L^{S}(\cdots)$ denotes the partial $L$-function with Euler  factors at  places   in $S$ removed.
\end{prop}
\begin{proof}
We follow \cite[Section~4.4]{Em} (or similarly \cite[Section~7]{II}) where this period is reduced to Ichino's triple product formula  \cite{Ic}.

We make a comment on the measures involved. In all the sources cited above the global measures are chosen to be the Tamagawa measure, which is then suitably factored. Our measures on $\mathbf{H}$ and $\mathbf{G}$ correspond to half the Tamagawa measure. This does not change anything on the left hand side (i.e.\ the period side) of the formula. This is because the re-scaling is implicitly absorbed by the assumption that $\Psi$ and $\varpi$ are $L^2$-normalized. On the other hand, we have to account for this normalization on the right hand side (i.e.\ the $L$-function side). See \cite[Remark~1.3]{Ic}. 

The local measures on $\mathbf{H}(\mathbb{Q}_v)$ can now be chosen as follows. Let $v=p$ be a finite place. We fix the Haar measure $\mu_{B_{1,p}}^{\times}$ on $B_{1,p}^{\times}$ such that $\mu_{B_{1,p}}^{\times}(\mathrm{GL}_2(\mathbb{Z}_p))=1$ if $B_{1,p}$ is split and $\mu_{B_{1,p}}^{\times}(\mathcal{O}_p^{\times})=(1-1/p)^{-1}$ if $B_{1,p}$ is division and $\mathcal{O}_p^{\times}$ is the unique maximal order. The measure $dh_p$ then arises as the quotient measure through $\mathbf{H}(\mathbb{Q}_p) = B_{1,p}^{\times}/\mathbb{Q}_p^{\times}$, where we use the standard measure on $\mathbb{Q}_p$.  At infinity we define
\begin{equation}
	\int_{\mathbf{H}(\mathbb{R})} f(h_{\infty})dh_{\infty} = \pi^2\sum_{\pm}\int_{\mathrm{SO}(2)}\int_{\mathrm{SO}(2)}\int_1^{\infty} f(k_1a(\pm y)k_2)(1-y^{-2})dydk_1dk_2.\nonumber
\end{equation}
Globally we find that
\begin{equation}
	dh = 2D_{B_1}^{-1}\zeta(2)^{-1} \prod_v dh_v \nonumber
\end{equation}
agrees with the Tamagawa measure on $\mathbf{H}$. See \cite[29.8.13]{Vo} and the surrounding discussion for more details.
\end{proof}

\begin{remark}
Note that in view of our conductor computation from Lemma \ref{lm:Asai_conductor} the factor $D_{B_1}^{-1}$ is the correct normalization. Indeed, this achieves that (modulo the local factors) subconvexity for $L(\frac{1}{2}, \mathrm{As}(\pi^{\flat})\times \sigma^{\mathrm{JL}})$ in the $D_{B_1}$-aspect corresponds to polynomial decay of the Weyl sums on the left hand side of the period formula.
\end{remark}

\begin{cor}\label{exP_II}
Let $\pi$ and $\sigma$ be cuspidal automorphic representations of $\mathbf{G}$ and $\mathbf{H}$ respectively. Suppose that $g$ is aligned, $g_{\infty} = 1$ and let $0\neq \Psi \in V_{\pi}^{K}$ and $0\neq \varpi\in V_{\sigma}^{U_g}$ be $L^2$-normalized. Let 
\begin{equation}
	S=\{p\mid 2D_{B_1}D_F\}\cup \{\infty\}.\nonumber
\end{equation}
Furthermore, write 
\begin{equation}
	\delta(\pi^{\flat},\sigma) = \delta(\eta_{\sigma,{\infty}}=\eta_{\pi,{\infty}})\cdot\prod_{p = \mathfrak{p}_1 \mathfrak{p}_2 \mid D_{B_2}}\delta(-\eta_{\sigma,p}=\eta_{\pi,{\mathfrak{p}_1}}\eta_{\pi,{\mathfrak{p}_2}}),\label{eq:def_pairity constraing}
\end{equation}
with the local root numbers of $\pi^{\flat,\mathrm{JL}}$ resp.\ $\sigma^{\mathrm{JL}}$.

Then we have
\begin{multline}
	\Big\vert \int_{Y_{\mathcal{D}}} \Psi(h)\overline{\varpi(hg^{-1})}d\mu_{\mathcal{D}}(h)\Big\vert^2 = \delta(\pi^{\flat},\sigma)\frac{2^{\omega(D_{B_1})}}{\varphi(D_{B_1})} \cdot  \frac{L^S(\frac{1}{2}, \mathrm{As}(\pi^{\flat})\times \sigma^{\mathrm{JL}})}{L^S(1,\pi^{\flat,\mathrm{JL}},\mathrm{Ad})L^S(1,\sigma^{\mathrm{JL}},\mathrm{Ad})} \\
	\cdot \alpha(\pi_{\infty},\sigma_{\infty})\cdot \prod_{\substack{p\mid D_{B_1}\\ p\text{ non-split in }F}}\alpha(\pi_{p},\sigma_{p})\nonumber
\end{multline}
where
\begin{equation}
	\alpha(\pi_{\infty},\sigma_{\infty}) = \frac{\zeta_F^S(2)}{2\zeta_{\mathbb{Q}}(2)}\int_{\mathbf{H}(\mathbb{R})}\frac{\langle \pi_{\infty}(g_{\infty}^{-1}h_{\infty}g_{\infty})\Psi_{\infty},\Psi_{\infty}\rangle_{\pi_{\infty}}}{\Vert \Psi_{\infty}\Vert_{\pi_{\infty}}^2}\cdot \frac{\overline{\langle \sigma_{\infty}(h_{\infty})\varpi_{\infty},\varpi_{\infty}\rangle_{\sigma_{\infty}}}}{\Vert \varpi_{\infty}\Vert_{\sigma_{\infty}}^2}dh_{\infty}\nonumber
\end{equation}
and  the local factors at non-split primes $p\mid D_{B_1}$ satisfy
\begin{equation}
	\alpha(\pi_{p},\sigma_{p}) \asymp 1, \nonumber
\end{equation}
while at all $v \in S$ we have $\alpha(\pi_{v},\sigma_{v}) >  0$ under the condition \eqref{eq:def_pairity constraing}. 
\end{cor}



\begin{proof}
We first recall from Lemma \ref{lem1}  that $\sharp \mathfrak{X}(\pi^{\flat})=1$. 
We 
compute the local integral at all   remaining finite places. We first note that in view of the computations from Example~\ref{split} and~\ref{non-split} it is sufficient to consider $v\in \{p\mid D_{B_1}\}$. Indeed, conjugating by a suitable element in $\mathbf{H}(\mathbb{Q}_p)$ reduces everything to the unramified integrals, which are for example computed in \cite[Section~3.3]{Em}.

Thus we consider a place $v=p$ where $B_{1,p}$ is non-split (i.e.\ division). Since $g_p$ is aligned, $\mathcal{O}_{g_p} = \mathcal{O}_{1, p}$ is the unique maximal order in $B_{1, p}$. We have to compute
\begin{equation}
	I_p = \int_{\mathbf{H}(\mathbb{Q}_p)}\frac{\langle \pi_p(g_p^{-1}h_pg_p)\Psi_p,\Psi_p\rangle_{\pi_p}}{\Vert \Psi_p\Vert_{\pi_p}^2}\cdot \frac{\overline{\langle \sigma_p(h_p)\varpi_p,\varpi_p\rangle_{\sigma_p}}}{\Vert \varpi_p\Vert_{\sigma_p}^2}dh_p.\nonumber
\end{equation}
Let $j\in B_{1,p}$ be such that $\mathrm{Nr}_{B_1}(j)=p$ and $j^2\in \mathbb{Q}_p$. Since $\sigma = \xi\circ \mathrm{Nr}_{B_1}$ for a quadratic, unramified character $\xi$ we find that $\sigma(j)\varpi_p = -\eta_{\sigma_{p}}\cdot\varpi_p$. We thus obtain
\begin{equation}
	I_p = \frac{1}{1-1/p}\left(1-\eta_{\sigma,v}\frac{\langle \pi_p(g_p^{-1}jg_p)\Psi_p,\Psi_v\rangle_{\pi_v}}{\Vert \Psi_v\Vert_{\pi_v}^2}\right).\label{formula}
\end{equation}
We first consider the case where $p\mathfrak{o}_F\mid D_{B_2}$, so that $B_{2,p} = B_{1,p}\times B_{1,p}$. In this case $\pi_p^{\flat} \cong \xi_1\circ \mathrm{Nr}_{B_1}\times \xi_2\circ \mathrm{Nr}_{B_1}$. One checks that $\pi_p(j)\Psi_p = \eta_{\pi,\mathfrak{p}_1}\eta_{\pi,\mathfrak{p}_2}\Psi_p$. We thus find that
\begin{equation}
	I_p=\delta_{-\eta_{\pi_{\mathfrak{p}_1}}\eta_{\pi_{\mathfrak{p}_2}}=\eta_{\sigma_{p}}} \frac{2}{1-1/p}.\nonumber
\end{equation}
Next we assume that $p$ is inert in $F$. Then $B_{2,p}$ is necessarily split. Since $\Psi\in V_{\pi}^{K}$, we have that   $\Psi_p$ is the spherical vector. Furthermore, $\gamma=g_p^{-1}jg_p\in \mathbb{O}_p\cong \mathrm{Mat}_2(\mathfrak{o}_{F, p})$ is some element with determinant $p$ such that $\gamma^2$ is central.  We can thus write $\gamma=k_1\mathrm{diag}(p,1)k_2$ for $k_1,k_2\in K_p^{\flat}$. At this point we insert \cite[Theorem~4.6.6]{Bu} to compute the spherical matrix coefficient for $\Psi_p^{\flat}$. With $q = p^2$  we obtain
\begin{equation}
	\frac{\langle \pi_p(g_p^{-1}jg_p)\Psi_p,\Psi_p\rangle_{\pi_p}}{\Vert \Psi_p\Vert_{\pi_p}^2} = 
		\frac{q^{\frac{1}{2}}\lambda_{\pi^{\flat}}(p\mathfrak{o}_F)}{1+q}.
\end{equation} 
We set $\alpha(\pi_p,\sigma_p) = \frac{1}{2}(1-p^{-1})I_p$. Our computation above  together with any non-trivial bound towards Ramanujan for $\pi^{\flat}$ shows that $\alpha(\pi_p,\sigma_p)\gg 1$. On the other hand we can trivially estimate $\alpha(\pi_p,\sigma_p)\leq 1$. 

	We finally show by direct computation that all local integrals are positive at $v = \infty$ and $v = p \mid 2D_F$, $p \nmid D_{B_1}$. In the finite case, one can check  that  
	$$I_p = \zeta_{F, p}(2) \frac{L_p(1/2, \text{As}(\pi^{\flat}) \times \sigma^{{\rm JL}})}{ L_p(1, \pi^{\flat, {\rm JL}}, \text{Ad})L_p(1,  \sigma^{{\rm JL}}, \text{Ad})}.$$
	(This would allow us to shrink the set $S$.) 
	We leave the standard computation to the interested reader and turn to the archimedean factors.  We set 
\begin{equation}
	\alpha(\pi_{\infty},\sigma_{\infty}) = \frac{\zeta_F^S(2)}{2\zeta_{\mathbb{Q}}(2)}\int_{\mathbf{H}(\mathbb{R})}\frac{\langle \pi_{\infty}(h_{\infty})\Psi_{\infty},\Psi_{\infty}\rangle_{\pi_{\infty}}}{\Vert \Psi_{\infty}\Vert_{\pi_{\infty}}^2}\cdot \frac{\overline{\langle \sigma_{\infty}(h_{\infty})\varpi_{\infty},\varpi_{\infty}\rangle_{\sigma_{\infty}}}}{\Vert \varpi_{\infty}\Vert_{\sigma_{\infty}}^2}dh_{\infty}.\nonumber
\end{equation}
We compute the remaining integral as follows. Let $\lambda$ be the Laplace-Beltrami eigenvalue of $\varpi_{\infty}$ and let $\omega_{\lambda}$ denote the unique bi-$\mathrm{SO}(2)$-invariant function with Laplace--Beltrami eigenvalue $\lambda$ normalized so that
	$\omega_{\lambda}(1)=\omega_{\lambda}(a(-1))=1$.  
Let $\eta_{\sigma_{\infty}}=\epsilon(\frac{1}{2},\sigma_{\infty}^{\mathrm{JL}},\psi_{\infty})$ denote the root number of $\sigma^{\mathrm{JL}}$ at infinity. Then we have
\begin{equation}
	\frac{\langle \sigma_{\infty}(h_{\infty})\varpi_{\infty},\varpi_{\infty}\rangle_{\sigma_{\infty}}}{\Vert \varpi_{\infty}\Vert_{\sigma_{\infty}}^2} = \omega_{\lambda}(h_{\infty})\cdot \begin{cases}
		1 &\text{ if }\det(h_{\infty})>0,\\
		\eta_{\sigma_{\infty}} &\text{ if }\det(h_{\infty})<0.
	\end{cases}\nonumber
\end{equation}
Similarly we define $\boldsymbol{\omega}_{\boldsymbol{\lambda}}$ for the unique $K_{\infty}$-invariant function on $\mathbf{G}(\mathbb{R})$ with suitable normalization. Again we find that
\begin{equation}
	\frac{\langle \pi_{\infty}(h_{\infty})\Psi_{\infty},\Psi_{\infty}\rangle_{\pi_{\infty}}}{\Vert \Psi_{\infty}\Vert_{\pi_{\infty}}^2} = \boldsymbol{\omega}_{\boldsymbol{\lambda}}(h_{\infty}) \cdot \begin{cases}
		1 &\text{ if }\det(h_{\infty})>0,\\
		\eta_{\pi_{\infty}} &\text{ if }\det(h_{\infty})<0.
	\end{cases}\nonumber
\end{equation}
We directly obtain that $\alpha(\pi_{\infty},\sigma_{\infty})=0$ if $\eta_{\sigma_{\infty}}\neq \eta_{\pi_{\infty}}$. We thus assume that equality holds. In this case we get
\begin{equation}
	\int_{\mathbf{H}(\mathbb{R})}\frac{\langle \pi_{\infty}(h_{\infty})\Psi_{\infty},\Psi_{\infty}\rangle_{\pi_{\infty}}}{\Vert \Psi_{\infty}\Vert_{\pi_{\infty}}^2}\cdot \frac{\langle \sigma_{\infty}(h_{\infty})\varpi_{\infty},\varpi_{\infty}\rangle_{\sigma_{\infty}}}{\Vert \varpi_{\infty}\Vert_{\sigma_{\infty}}^2}dh_{\infty} = 4\pi^2\int_0^{\infty}\boldsymbol{\omega}_{\boldsymbol{\lambda}}(a(e^u)) \omega_{\lambda}(a(e^u)) \sinh(u)du.\nonumber
\end{equation} 
Recall that
\begin{equation}
	\omega_{\lambda}(a(e^u)) = P_{-\frac{1}{2}+it}\left(\cosh(u)\right) \text{ for }\lambda=\frac{1}{4}+t^2.\nonumber
\end{equation}
We now have to consider two cases. First, if $F_{\infty} = \mathbb{C}$, then
\begin{equation}
	\boldsymbol{\omega}_{\boldsymbol{\lambda}}(a(e^u)) = \frac{\sin(\mathbf{t}u)}{\mathbf{t}\sinh(u)} \text{ where }\boldsymbol{\lambda}= 1+\mathbf{t}^2. \nonumber
\end{equation}
In this case we compute
\begin{equation}
	4\pi^2\int_0^{\infty}\boldsymbol{\omega}_{\boldsymbol{\lambda}}(a(e^u)) \omega_{\lambda}(a(e^u)) \sinh(u)du = \frac{4\pi^2}{\mathbf{t}}\int_0^{\infty} \sin(\mathbf{t}u)P_{-\frac{1}{2}+it}(\cosh(u))du.\nonumber
\end{equation}
The following identity can readily be deduced from \cite[p.\ 181 (15)]{Er}:
\begin{equation}
	\frac{4\pi^2}{\mathbf{t}}\int_0^{\infty} \sin(\mathbf{t}u)P_{-\frac{1}{2}+it}(\cosh(u))du = 	\frac{1}{\mathbf{t}}\cdot \sinh(\pi \mathbf{t}) \prod_{\epsilon, \epsilon_1 \in \{\pm 1\}} \Gamma\Big(\frac{1}{4}+\frac{i}{2}(\epsilon  t+ \epsilon_1\mathbf{t})\Big)
	.\nonumber
\end{equation}
This completes the computation of $\alpha(\pi_{\infty},\sigma_{\infty})$ in this case. 

Next, if $F$ is real, then 
\begin{equation}
	\boldsymbol{\omega}_{\boldsymbol{\lambda}}(a(e^u)) = P_{-\frac{1}{2}+it_1}\left(\cosh(u)\right) P_{-\frac{1}{2}+it_2}\left(\cosh(u)\right), \text{ where }\mathbf{\lambda} = \Big(\frac{1}{4}+t^2_1,\frac{1}{4}+t^2_2\Big). \nonumber
\end{equation}
Inserting this expression in the integral yields
\begin{align}
	&4\pi^2\int_0^{\infty}\boldsymbol{\omega}_{\boldsymbol{\lambda}}(a(e^u)) \omega_{\lambda}(a(e^u)) \sinh(u)du \\
	&=  4\pi^2\int_0^{\infty} P_{-\frac{1}{2}+it_1}(\cosh(u))P_{-\frac{1}{2}+it_2}(\cosh(u))P_{-\frac{1}{2}+it}(\cosh(u))\sinh(u) du \nonumber\\
	&= \pi^{-3}\cosh(\pi t)\cosh(\pi t_1)\cosh(\pi t_2)\cdot \prod_{\epsilon ,\epsilon_1,\epsilon_2\in \{\pm 1\}}\Gamma\left(\frac{1}{4}+\frac{i}{2}(\epsilon t+\epsilon_1\mathbf{t}_1+\epsilon_2\mathbf{t}_2)\right).\nonumber
\end{align}
The evaluation of this integral can for example be found in \cite[Section~3]{Miz}.
\end{proof}


\section{Effective equidistribution}

We  consider data of the form $\mathcal{D}=(\mathbf{H}, i, g)$, where $\mathbf{H}$ is as above, $i\colon \mathbf{H}\to \mathbf{G}$ is an algebraic homomorphism  with finite kernel and $g\in \mathbf{G}(\mathbb{A})$. We are mostly taking $i$ to be the obvious embedding arising from the inclusion $\mathbf{H}\subseteq \mathbf{G}$. In this case we simply write $\mathcal{D}=(\mathbf{H},g)$.  We associate the homogeneous set
\begin{equation}
	Y_{\mathcal{D}} = i(\mathbf{H}(\mathbb{Q})\backslash \mathbf{H}(\mathbb{A}))g \subseteq X.\nonumber
\end{equation}
This carries a natural measure coming from the uniform probability measure on $\mathbf{H}(\mathbb{Q})\backslash \mathbf{H}(\mathbb{A})$, which we denote by $\mu_{\mathcal{D}}$.

Next, we need to define an intrinsic volume of the homogeneous  sets $Y_{\mathcal{D}}$ that measures their (arithmetic) complexity. To do so, we follow \cite[Section~1.3]{EMMV} and let $\mathbf{H}_{\mathcal{D}}(\mathbb{A}) = g^{-1}i(\mathbf{H}(\mathbb{A}))g$. We let $m_{\mathcal{D}}$ be the Haar measure on this group normalized so that it projects to $\mu_{\mathcal{D}}$ under the map $\mathbf{H}_{\mathcal{D}}(\mathbb{A})\ni h\mapsto gh\in Y_D$. For a fixed open neighborhood $\Omega_0\subseteq \mathbf{G}(\mathbb{A})$ of the identity (with compact closure) we define
\begin{equation}
	\mathrm{vol}(Y_{\mathcal{D}}) = m_{\mathcal{D}}(\mathbf{H}_{\mathcal{D}}(\mathbb{A})\cap \Omega_0)^{-1}.\nonumber
\end{equation}
It turns out that the dependence on $\Omega_0$ is mild, so that this is a very useful notion. See \cite[Section 2.3]{EMMV} for more details. We recall the definition of the Sobolev-norms $\mathcal{S}_{d}$ from \cite[Section~A.3]{EMMV}. We write
\begin{equation}
	\pi^0f(g) = \int_Xf(xg)d\mu_X(x) \nonumber
\end{equation}
for the projection on the constant function in $L^2(X,\mu_X)$.

We now state the effective equidistribution theorem \cite[Theorem~1.5]{EMMV} in our notation.

\begin{prop}\label{eff_equi}
	Let $\mathcal{D} = (\mathbf{H},i,g)$ be a datum and associate the homogeneous set $Y_{\mathcal{D}}$ with the corresponding homogeneous measure $\mu_{\mathcal{D}}$. Then we have
	\begin{equation}
		 \int_{Y_{\mathcal{D}}}fd\mu_{\mathcal{D}} - \pi^0f(g) \ll_{\mathbf{G}} \mathrm{vol}(Y_{\mathcal{D}})^{-\kappa_1}\cdot \mathcal{S}_{d_0}(f), \nonumber
	\end{equation}
	for all $f\in \mathcal{C}_c^{\infty}(X)$. Here $\kappa_1>0$ and $d_0\in \mathbb{N}$ are constants depending only on $\textrm{dim}(\mathbf{G})$.
\end{prop}
\begin{proof}
	Let us explain why the statement above follows from the results in \cite{EMMV}. Since $\mathbf{H}$ is not simply connected we have to implement the argument sketched in \cite[Section~7.11]{EMMV}.
	
	Recall that $\mathbf{H}'$ is the simply connected cover of $\mathbf{H}$ and write $\pi\colon \mathbf{H}'\to \mathbf{H}$ for the covering map. We consider
	\begin{equation}
		\widetilde{H} = \mathbf{H}(\mathbb{Q})\cdot \pi(\mathbf{H}'(\Bbb{A})).\nonumber
	\end{equation}
	Note that $\widetilde{H}\subseteq \mathbf{H}(\mathbb{A})$ is normal and $\mathbf{H}(\mathbb{A})/\widetilde{H}$ is a compact abelian group. Let $\nu$ denote the probability Haar measure on $\mathbf{H}(\mathbb{A})/\widetilde{H}$.
	
	Given $h\in \mathbf{H}(\mathbb{A})/\widetilde{H}$ we can now define 
	\begin{equation}
		Y_{\mathcal{D}_{\pi,h}} = \mathbf{G}(\mathbb{Q})\backslash \mathbf{G}(\mathbb{Q})\pi(\mathbf{H}'(\mathbb{A}))hg.\nonumber
	\end{equation}
	This is a homogeneous set associated to the datum $\mathcal{D}_{\pi,h} = (\mathbf{H}',\pi,hg)$, and we associate the measure $\mu_{\mathcal{D}_{\pi,h}}$. Recall the definition of $\textrm{vol}(Y_{\mathcal{D}_{\pi,h}})$ from \cite[(1.1)]{EMMV} and observe that
	\begin{equation}
		\textrm{vol}(Y_{\mathcal{D}_{\pi,h}}) = \textrm{vol}(Y_{\mathcal{D}_{\pi,1}}).\nonumber
	\end{equation}
	We observe that
	\begin{equation}
		\int_{Y_{\mathcal{D}}}fd\mu_{\mathcal{D}}  = \int_{\mathbf{H}(\mathbb{A})/\widetilde{H}}\int_{Y_{\mathcal{D}_{\pi,h}}} f d\mu_{\mathcal{D}_{\pi,h}}d\nu(h).\nonumber
	\end{equation}
	
	We now introduce the decomposition
	\begin{equation}
		L^2(X,\mu_X) = L_0^2(X,\mu_X) \oplus L^2(X,\mu_X)^{\mathbf{G}(\mathbb{A})^+},\nonumber
	\end{equation}
	where $L^2(X,\mu_X)^{\mathbf{G}(\mathbb{A})^+}$ denotes the space of $\mathbf{G}(\mathbb{A})^+$-invariant functions. Given $f\in \mathcal{C}_c^{\infty}(X)$ we define
	\begin{equation}
		\pi^+f(x) = \int_Xf d\mu_{x\mathbf{G}(\mathbb{A})^+}.\nonumber
	\end{equation}
	This extends to an orthogonal projection
	\begin{equation}
		\pi^+\colon L^2(X,\mu_X) \to L^2(X,\mu_X)^{\mathbf{G}(\mathbb{A})^+}.\nonumber
	\end{equation}
	In our current set-up one can now verify that
	\begin{equation}
		\pi^0f(g) = \int_{\mathbf{H}(\mathbb{A})/\widetilde{H}}\pi^+f(hg)d\nu(h).\nonumber 
	\end{equation}
	
	We now apply \cite[Theorem~1.5]{EMMV} to $\mathcal{D}_{\pi,h}$ and obtain
	\begin{multline}
		\Big \vert \int_{Y_{\mathcal{D}}}fd\mu_{\mathcal{D}} - \pi^0f(g)\Big\vert \leq  \int_{\mathbf{H}(\mathbb{A})/\widetilde{H}}  \Big\vert \int_{Y_{\mathcal{D}_{\pi,h}}}fd\mu_{\mathcal{D}_{\pi,h}} - \pi^+f(hg)\Big\vert d\nu(h)  \\ 
		\ll_{\mathbf{G}} \textrm{vol}(Y_{\mathcal{D}_{\pi,1}})^{-\kappa_1}\cdot \mathcal{S}_{d_0}(f).\nonumber
	\end{multline}
	We still have to show that $\textrm{vol}(Y_{\mathcal{D}_{\pi,1}})\gg \mathrm{vol}(Y_{\mathcal{D}})^{\kappa_2}$ for some $\kappa_2>0$. This step is omitted in \cite[Section~7.11]{EMMV}. We sketch the argument for our particular situation, where it simplifies considerably. First, set $U_{g_p}' = U_{g_p}\cap \pi(\mathbf{H}'(\mathbb{Q}_p))$ and $i_p = [U_{g_p}\colon U_{g_p}']$. One checks that for $p\neq 2$ we have $i_p\mid 4$ and $i_p=2$ for aligned $g_p$. Thus, let $S$ denote a finite set of primes containing $2$ and all $p$'s where $g_p$ is not aligned. The set-up from \cite[Section~5.3-5.8]{EMMV} and \cite[Lemma~5.9]{EMMV} allow us to locally compute the relevant Tamagawa measures and establish that
	\begin{equation}
		\frac{\mathrm{vol}(Y_{\mathcal{D}})}{\textrm{vol}(Y_{\mathcal{D}_{\pi,1}})} \asymp  \prod_{p\in S}\frac{2}{i_p}.\nonumber
	\end{equation}
	We thus conclude that
	\begin{equation}
		\mathrm{vol}(Y_{\mathcal{D}}) \ll 2^{\sharp S}\cdot \textrm{vol}(Y_{\mathcal{D}_{\pi,1}}).\nonumber
	\end{equation}
	One verifies, using \cite[B.18]{EMMV} for example, that $2^{\sharp S}\ll \textrm{vol}(Y_{\mathcal{D}_{\pi,1}})$. This establishes the desired lower bound for $\textrm{vol}(Y_{\mathcal{D}_{\pi,1}})$ with $\kappa_2 = \frac{1}{2}$.
\end{proof}

The following corollary verifies our assumption \eqref{1}.

\begin{cor}\label{cor:est}
There are absolute constants $A_1,A_2\in \mathbb{R}_{>0}$ and $\kappa_0>0$ depending only on $\mathbf{G}$ such that the following holds. For a datum $\mathcal{D}=(\mathbf{H},g)$ with $g$ aligned and discriminant $\delta_{g}$ and an $L^2$-normalized Maa\ss\  cusp form $f\in L^2_{\mathrm{cusp}}(X/K(m))$ we have 
\begin{equation}
	\int_{Y_{\mathcal{D}}}fd\mu_{\mathcal{D}} \ll_{\mathbf{G}} \mathrm{Nr}(\delta_{g})^{-\kappa_0}\cdot m^{A_1}(1+\Vert\mu_f\Vert)^{A_2}.\nonumber
\end{equation}
Here $\mu_f$ is the spectral parameter of $f$.
\end{cor}
\begin{proof}
Note that $f$ is by assumption smooth and orthogonal to the constant function.\footnote{Due to our running assumption $B_2$ is non-split, so that $X$ is compact.} Thus, we can apply Proposition~\ref{eff_equi} and get
\begin{equation}
	\int_{Y_{\mathcal{D}}}fd\mu_{\mathcal{D}} \ll_{\mathbf{G}} \mathrm{vol}(Y_{\mathcal{D}})^{-\kappa_0}\cdot \mathcal{S}_{d_0}(f).
\end{equation}
After unpacking the definition of the adelic Sobolev norm we get $\mathcal{S}_{d_0}(f)\ll_{\mathbf{G}} m^{A_1}(1+\Vert \mu_f\Vert)^{A_2}$.

The remaining task is to show that $\mathrm{vol}(Y_{\mathcal{D}}) \gg_{\mathbf{G}}   \mathrm{Nr}(\delta_{g})^{r}$ for some $r>0$. Recall the definition of $\mathrm{vol}(Y_{\mathcal{D}})$ and recall from \cite[Section~2.3]{EMMV} that we can choose $\Omega_0$ to our advantage. We will take $\Omega_0=\Omega_{0,\infty}\cdot K_{\mathrm{f}}$. We then obtain
\begin{equation}
	\mathrm{vol}(Y_{\mathcal{D}}) = \mu_{\mathbf{H}}(\mathbf{H}(\mathbb{A}) \cap g\Omega_{0}g^{-1})^{-1} = \mu_{\mathbf{H}(\mathbb{R})}(\mathbf{H}(\mathbb{R})\cap g_{\infty}\Omega_{0,\infty}g_{\infty}^{-1})^{-1}\cdot \mu_{\mathbf{H}(\mathbb{A}_{\mathrm{f}})}((U_{ g})_{\mathrm{f}})^{-1}.\nonumber
\end{equation}
By definition of $\mathcal{O}_{g_p}$ and the local discriminants $\delta_{g_p}$ we find that 
\begin{equation}
	\mu_{\mathbf{H}(\mathbb{A}_{\mathrm{f}})}((U_{ g})_{\mathrm{f}})^{-1} \gg \mathrm{Nr}(\delta_{g})^{1-\epsilon}, \nonumber
\end{equation}
since it is clear from our assumption that  $g_{\infty}$ is aligned that the archimedean piece is bounded from below. This completes the proof.
\end{proof}

\section{Hecke operators revisited}

In this section we consider again the groups $\mathbf{H}\subseteq \mathbf{G} \subseteq \mathbf{G}^{\flat}$ and fix a datum $\mathcal{D}=(\mathbf{H},g)$ for $g\in \mathbf{G}(\Bbb{A})$. Let $m\in \mathbb{N}$ be such that for every $p\mid m$ we have $\delta_{g_p}=\mathbb{Z}_p$. In particular, $g_p$ is aligned. We also assume that $(m,2D_FD_{B_1})=1$.

Let $\pi$ be a cuspidal automorphic representation of $\mathbf{G}$ and let $0\neq \Psi\in V_{\pi}^K$. Recall that we have a map
\begin{equation}
	\mathbf{H}(\mathbb{Q})\backslash \mathbf{H}(\mathbb{A})\ni \mathbf{H}(\mathbb{Q})h \mapsto \mathbf{G}(\mathbb{Q})hg\in Y_{\mathcal{D}}\subseteq X.\nonumber
\end{equation}
Using this we define
\begin{equation}
	\Psi\vert_{\mathcal{D}}(h) = \Psi(hg).\nonumber
\end{equation}
Recall that as in Section~\ref{sec3} we extend $\pi$ to a representation $\pi^{\flat}$ of $\mathbf{G}^{\flat}$ and fix $\Psi^{\flat}\in V_{\pi^{\flat}}$ with $\Psi^{\flat}\vert_{\mathbf{G}(\mathbb{A})}=\Psi$. In particular, 
\begin{equation}
	\Psi\vert_{\mathcal{D}} = \Psi(hg) = \Psi^{\flat}(hg) = \Psi^{\flat}\vert_{\mathcal{D}}.\nonumber
\end{equation}

Note that, since $\Psi$ is assumed to be cuspidal, we have $\Psi\vert_{\mathcal{D}}\in L^2(\mathbf{H}(\mathbb{Q})\backslash \mathbf{H}(\mathbb{A}))$. Furthermore, $\Psi\vert_{\mathcal{D}}$ is right-$U_{g}$-invariant. It thus makes sense to define 
\begin{equation}
	T^{\mathbf{H},g}_m\Psi\vert_{\mathcal{D}} \in L^2(\mathbf{H}(\mathbb{Q})\backslash \mathbf{H}(\mathbb{A})).
\end{equation}
Our goal is to define $\Psi_m\in V_{\pi}$ such that $\Psi_m\vert_{\mathcal{D}} = T^{\mathbf{H},g}_m\Psi\vert_{\mathcal{D}}.$ Note that $\Psi_m$ will not necessarily be right-$K$-invariant.

\begin{lemma}[Definition and Lemma]
Let $v=p \nmid 2D_{B_1}D_F$ be a place of $\mathbb{Q}$ and write
\begin{equation}
	\mathcal{O}_{g_p}(p^k) = \bigsqcup_i \mathfrak{r}_i \cdot U_{ g_p},\nonumber
\end{equation}
for representatives $\mathfrak{r}_i\in B_{1,p}^{\times}$. Define
\begin{equation}
	\Psi_{p^k}(x) = \sum_i \Psi(xg^{-1}\mathfrak{r}_ig). \nonumber
\end{equation}
Then $T^{\mathbf{H},g_p}_{p^k}(\Psi\vert_{\mathcal{D}}) = \Psi_{p^{k}}\vert_{\mathcal{D}}$ and $\Psi_{p^k}\in V_{\pi}^{K(p^k)}$.
\end{lemma}
\begin{proof}
It is straightforward to check that $\Psi_{p^k}\in V_{\pi}$ is well-defined, i.e.\ independent of the choice of representatives $\mathfrak{r}_i$. Verifying the identity  $T^{\mathbf{H},g_p}_{p^k}(\Psi\vert_{\mathcal{D}}) = \Psi_{p^{k}}\vert_{\mathcal{D}}$ is done by formal computation using the definitions.

We have to verify the right $K(p^k)$-invariance of $\Psi_{p^k}$. We can do so by working locally at $v=p$. From Definition \ref{loc_disc} we have 
\begin{equation}
	\mathcal{O}_{g_p} \subseteq  g_p\mathbb{O}_pg_{p}^{-1}.\nonumber
\end{equation}
(For brevity we omit the embedding $\iota\colon B_1\to B_2$ from the notation.) Given $ x\in \mathcal{O}_{g_p}(p^k)$ there is $x'\in \mathcal{O}_{g_p}$ with $x^{-1} = \frac{1}{\textrm{Nr}_{B_1}(x)}x'$.  For $A\in g_p\mathbb{O}_pg_p^{-1}$ we then compute
\begin{equation}
	x^{-1}(1+p^kA)x = 1+\frac{p^k}{\textrm{Nr}_{B_1}(x)} x'Ax \in g_p\mathbb{O}_pg_p^{-1}.\nonumber
\end{equation}
After checking the norm conditions, which is straightforward, we find that $g_p^{-1}x^{-1}g_pK_p(p^k)g_p^{-1}xg_p\subseteq K_p$ for all $x$ appearing in the sum defining $\Psi_{p^k}$. This completes the proof.
\end{proof}

\begin{lemma}\label{lm:constant_contribution}
In our current set-up we let $v=p\nmid 2D_{B_1}D_F$ be a place of $\mathbb{Q}$, $k\in \mathbb{Z}_{\geq 0}$ and write
\begin{equation}
	\mathcal{O}_{g_p}(p^k) = \bigsqcup_j U_{ g_p} t_j U_{ g_p}, \label{assumption}
\end{equation}
for $t_j\in B_{1,p}^{\times}$. Then for $\Psi\in V_{\pi}^{K}$ we have
	\begin{equation}
		\int_{X} \Psi(x)\overline{\Psi_{p^k}(x)}dx = \sum_j \frac{\mathrm{deg}(U_{ g_p}t_{j} U_{ g_p})}{\mathrm{deg}(K_pg_p^{-1}t_jg_pK_p)} \langle \Psi,T^{\mathbf{G}}_{g_p^{-1}t_jg_p}\Psi\rangle .\nonumber
	\end{equation}
\end{lemma}
\begin{proof}
We start by writing
\begin{align}
	\int_{X} \Psi(x)\overline{\Psi_{p^k}(x)}dx &= \mathrm{Vol}(K(p^k))\sum_{\kappa\in K/K(p^k)} \int_{X/K} \Psi(x\kappa)\overline{\Psi_{p^k}(x\kappa)}dx \nonumber\\
	&= \mathrm{Vol}(K(p^k))\int_{X/K} \Psi(x) \sum_{\kappa\in K/K(p^k)} \overline{\Psi_{p^k}(x\kappa)}dx.\nonumber
\end{align}
Now we recall the definition of $\Psi_{p^k}$. Note that we can choose the representatives $(\mathfrak{r}_i)_i$ to be compatible with \eqref{assumption}. This allows us to group them by $j$ and we write
\begin{equation}
	 U_{ g_p} t_j U_{ g_p} = \bigcup_{i}\mathfrak{r}_{j,i} U_{ g_p}.\nonumber
\end{equation}
Inserting this above yields
\begin{equation}
	 \sum_{\kappa\in K/K(p^k)} \Psi_{p^k}(x\kappa) = \sum_j\sum_{\kappa\in K/K(p^k)} \sum_{i}\Psi(x\kappa g^{-1}\mathfrak{r}_{j,i}g). \nonumber 
\end{equation}
In the $\kappa$- and $i$-sum on the right hand side we are implicitly summing over the following  cosets:
$$
	\{\kappa g_p^{-1}\mathfrak{r}_{j,i}g_pK_p\colon \kappa\in K_p/K_p(p^k) \text{ and }\mathfrak{r}_{j,i}\in U_{ g_p}t_{j} U_{ g_p}/U_{ g_p} \}=K_pg_p^{-1}t_{j}g_pK_p/K_p. $$
We thus obtain
\begin{equation}
	\sum_{\kappa \in K/K(p^k)} \Psi_{p^k}(x\kappa) = [K\colon K(p^k)]\sum_j \frac{\mathrm{deg}(U_{ g_p}t_{j} U_{ g_p})}{\mathrm{deg}(K_pg_p^{-1}t_jg_pK_p)}\int_{K_pg_p^{-1}t_jg_pK_p} \Psi(x\kappa)d\mu_{\mathbf{G}(\mathbb{Q}_p)}'(\kappa).\nonumber
\end{equation}
We recognise the remaining bit as the Hecke operator $T^{\mathbf{G}}_{g_p^{-1}t_jg_p}$. Inserting this above leads to
\begin{multline}
	\int_{X} \Psi(x)\overline{\Psi_{p^k}(x)}dx = \underbrace{\mathrm{Vol}(K(p^k))[K\colon K(p^k)]}_{=\mathrm{Vol}(K)} \sum_j \frac{\mathrm{deg}(U_{ g_p}t_{j} U_{ g_p})}{\mathrm{deg}(K_pg_p^{-1}t_jg_pK_p)} \\ \cdot  \int_{X/K}\Psi(x)\overline{T^{\mathbf{G}}_{g_p^{-1}t_jg_p}\Psi(x)}dx.\nonumber
\end{multline}
After extending the domain of integration from $X/K$ to $X$ we are finished.
\end{proof}

In the next result we compute the Hecke correspondence given in the previous Lemma explicitly for the most important cases. This provides our assumption \eqref{2}. 

\begin{lemma}\label{important}
Let $v=p$ be a finite place of $\mathbb{Q}$ with $p\nmid 2D_F$, such that $B_{1,p}$ is split and $g_p$ is aligned. Then, for $\Psi\in V_{\pi}^K$ we have
\begin{equation}
	\int_{X} \Psi(x)\overline{\Psi_{p^k}(x)}dx =  \xi_{\pi}(p^k)\cdot  \Vert \Psi\Vert_X^2,\nonumber
\end{equation}
where $\xi_{\pi}(p^k)$ is given by
\begin{equation}
	\xi_{\pi}(p^k)=\frac{p(p+1)}{p^{2}+1}\cdot \left(\lambda_{\pi^{\flat}}^{\mathrm{As}}(p^k)-\frac{\delta_{k\geq 2}}{p^{2}}\lambda_{\pi^{\flat}}^{\mathrm{As}}(p^{k-2}) - \delta_{2 \mid k} \right) + \delta_{2\mid k} \nonumber
\end{equation}
if $p$ is inert in $F$ and
\begin{equation}
\begin{split}
&	\xi_{\pi}(p^k)\\
	&=\frac{p}{p+1}\cdot \left(\lambda_{\pi^{\flat}}^{\mathrm{As}}(p^k)+\frac{\delta_{k\geq 2}}{p^{2}}\lambda_{\pi^{\flat}}^{\mathrm{As}}(p^{k-2})-\frac{1}{p}\sum_{j=0}^{\lfloor \frac{k-2}{2}\rfloor}(\lambda_{\pi^{\flat}}(p^{k-2-2j}\cdot \mathfrak{p}_1^2)+\lambda_{\pi^{\flat}}(p^{k-2-2j}\cdot \mathfrak{p}_2^2))\right) + \frac{\delta_{2\mid k}}{p+1} \nonumber
	\end{split}
\end{equation}
if $p\mathfrak{o}_F=\mathfrak{p}_1\mathfrak{p}_2$ is split. In particular, we have $$\xi_{\pi}(p) = \lambda_{\pi^{\flat}}^{\mathrm{As}}(p) + O\Big(\frac{1 + |\lambda_{\pi^{\flat}}^{\mathrm{As}}(p)|}{p}\Big).$$
\end{lemma}

Here we follow the usual convention that Hecke eigenvalues vanish on negative prime powers. 

\begin{proof}
Because $B_{1,p}$ is split, we can assume, without loss of generality, that $B_{1,p}=\mathrm{Mat}_{  2}(\mathbb{Q}_p)$, $B_{2,p} = \mathrm{Mat}_{  2}(F\otimes \mathbb{Q}_p)$, $\mathbb{O}_p=\mathrm{Mat}_{  2}(\mathfrak{o}_F \otimes \mathbb{Z}_p)$ and that the embedding $\iota\colon B_{1,p}\to B_{2,p}$ is the canonical extension of the standard embedding $\mathbb{Q}_p \to F\otimes \mathbb{Q}_p$. (Indeed, this can be achieved by a harmless modification of $g_p$ if necessary.)	
	
Because $g_p$ is aligned and $\mathbf{H}(\mathbb{Q}_p)\cong \mathrm{PGL}_2(\mathbb{Q}_p)$ we can find $h_p\in  \mathbb{H}(\mathbb{Q}_p)$ such that\footnote{The notational clash between $U_{g_p}$ and $U_p$ will not lead to confusion}
\begin{equation}
	U_{ g_p} = h_pU_ph_p^{-1} \text{ for }U_p\cong \mathrm{PGL}_2(\mathbb{Z}_p).\nonumber
\end{equation}
Let $a(x)=\mathrm{diag}(x,1)$, then we find that
\begin{equation}
	\mathcal{O}_{g_p}(p^k) = \bigsqcup_{j=0}^{\lfloor k/2\rfloor} U_{ g_p}h_pa(p^{k-2j})h_p^{-1}U_{ g_p}.\nonumber
\end{equation}
In the notation of Lemma~\ref{lm:constant_contribution} we can take $t_j=h_pa(p^{k-2j})h_p^{-1}$. It is also well known that
\begin{equation}
	\mathrm{deg}(U_{ g_p}t_j U_{ g_p}) = \mathrm{deg}(U_{p}a(p^{k-2j}) U_{p}) = \begin{cases} 1, & k-2j = 0,\\ p^{k-2j-1}(p+1), &k-2j > 0.\end{cases}\nonumber 
\end{equation}

We now have to consider different cases depending on the splitting behavior of $p$ in $F$.

First, suppose that $p$ is inert and write $(p)_{\mathfrak{o}_F} = \mathfrak{p}$. We have $F\otimes \mathbb{Q}_p = F_{\mathfrak{p}}$ and are in the situation of Example~\ref{non-split}. Using the computation from this example we check that $g_p^{-1}t_jg_p \in K_p^{\flat} a(p^{k-2j})K_p^{\flat}$. One thus checks that
\begin{equation}
	\mathrm{deg}(K_pg_p^{-1}t_jg_pK_p) = \begin{cases}
		p^{2k-4j-2}(p^2+1) &\text{ if }2j < k, \\
		1, & 2j = k.
	\end{cases}\nonumber
\end{equation}
We claim that
\begin{equation}
	\xi_{\pi}(p^k) = \frac{p(p+1)}{p^2+1}\cdot \left(\lambda_{\pi^{\flat}}^{\mathrm{As}}(p^k)-\frac{\delta_{k\geq 2}}{p^2}\lambda_{\pi^{\flat}}^{\mathrm{As}}(p^{k-2})\right) - \frac{p-1}{p^2 + 1} \delta_{2\mid k}.\label{claimsplit}
\end{equation}
We start by temporarily setting 
\begin{equation}
	T^{\mathbf{G}^{\flat}}_{K_p^{\flat}a(p^r)K_p^{\flat}}\Psi^{\flat} = \tilde{\lambda}(p^r)\Psi^{\flat}.\nonumber
\end{equation}
In this notation we have established 
\begin{equation}
	\xi_{\pi}(p^k) = \frac{p(p+1)}{p^2+1}\cdot \sum_{j=0}^{\lfloor k/2\rfloor} p^{2j-k}\tilde{\lambda}(p^{k-2j})  - \frac{p-1}{p^2 + 1} \delta_{2\mid k}.\label{knwon_split}
\end{equation}
We will start from \eqref{claimsplit} and work our way backwards. First, using \eqref{eq:formula_asai_coeff} yields
\begin{equation}
	\lambda_{\pi^{\flat}}^{\mathrm{As}}(p^k)-\frac{1}{p^2}\lambda_{\pi^{\flat}}^{\mathrm{As}}(p^{k-2}) = \lambda_{\pi^{\flat}}(p^k) + (1-p^{-2})\sum_{j=0}^{\lfloor \frac{k-2}{2}\rfloor}\lambda_{\pi^{\flat}}(p^{k-2-2j}).\nonumber
\end{equation}
We now recall that by the definition of the Hecke operators in $\mathbf{G}^{\flat}$ we have 
\begin{equation}
	\lambda_{\pi^{\flat}}(p^r) = \frac{1}{p^r}\sum_{j=0}^{\lfloor r/2\rfloor} \tilde{\lambda}(p^{r-2j}).\nonumber
\end{equation}
Inserting this above yields
\begin{align}
	\lambda_{\pi^{\flat}}^{\mathrm{As}}(p^k)-\frac{1}{p^2}\lambda_{\pi^{\flat}}^{\mathrm{As}}(p^{k-2}) &= \frac{1}{p^k}\sum_{r=0}^{\lfloor k/2\rfloor} \tilde{\lambda}(p^{k-2r}) + (1-p^{-2})\sum_{j=0}^{\lfloor \frac{k-2}{2}\rfloor} \frac{1}{p^{k-2-2j}}\sum_{r=0}^{\lfloor \frac{k-2}{2}\rfloor-j} \tilde{\lambda}(p^{k-2-2j-2r}) \nonumber\\
	&= \frac{1}{p^k}\tilde{\lambda}(p^k) + \sum_{r=1}^{\lfloor k/2\rfloor}\left(\frac{1}{p^k}+(1-p^{-2})\sum_{j=0}^{r-1}\frac{1}{p^{k-2-2j}}\right) \tilde{\lambda}(p^{k-2r}) \nonumber\\
	&= \sum_{r=0}^{\lfloor k/2\rfloor} \frac{1}{p^{k-2r}}\tilde{\lambda}(p^{k-2r}).\nonumber
\end{align}
Multiplying both sides by  $\frac{p(p+1)}{p^2+1}$ and subtracting $\frac{p-1}{p^2+1} \delta_{2\mid k}$, we recognise \eqref{knwon_split} and the argument is complete.


Secondly, suppose that $p$ is split in $F$. 
We write $p\mathfrak{o}_F = \mathfrak{p}_1\mathfrak{p}_2$. In this case we are in the set-up discussed in Example~\ref{split}. In particular, we can assume that $g_p=(h_p,h_p)$ and thus $g_p^{-1}t_jg_p = (a(p^{k-2j}),a(p^{k-2j}))$. We find that
\begin{equation}
	\mathrm{deg}(K_pg_p^{-1}t_jg_pK_p) = \begin{cases} p^{2k-4j-2}(p+1)^2, & 2j < k,\\ 1, & 2j = k.\end{cases}\nonumber
\end{equation}
We adapt our notation from above and set
\begin{equation}
	T^{\mathbf{G}^{\flat}}_{K_p^{\flat}(a(p^r),a(p^s)K_p^{\flat}}\Psi^{\flat} = \tilde{\lambda}(p^r,p^s)\Psi^{\flat}.\nonumber
\end{equation}
(Note that without the $\flat$'s we are only allowed to consider $r=s$.) We then obtain
\begin{equation}
	\xi_{\pi}(p^k) = \frac{p}{p+1}\sum_{j=0}^{\lfloor k/2 \rfloor} p^{2j-k}\tilde{\lambda}(p^{k-2j},p^{k-2j}) + \frac{\delta_{2\mid k}}{p+1}.\nonumber
\end{equation}
We make the observation that
\begin{equation}
	p^{2j-k}\tilde{\lambda}(p^{k-2j},p^{k-2j}) = \Big(\lambda_{\pi^{\flat}}(\mathfrak{p}_1^{k-2j})-\frac{1}{p}\lambda_{\pi^{\flat}}(\mathfrak{p}_1^{k-2-2j})\Big)\Big(\lambda_{\pi^{\flat}}(\mathfrak{p}_2^{k-2j})-\frac{1}{p}\lambda_{\pi^{\flat}}(\mathfrak{p}_2^{k-2-2j})\Big).\nonumber
\end{equation}
The desired identity follows quickly after inserting this above. 
\end{proof}


In general, given $m\in \mathbb{N}$ with $(m,2D_FD_{B_1})=1$ we define $\Psi_m$ inductively by writing $\Psi_{m} = \Psi_{p^k}'$, where $\Psi'=\Psi_{m'}$ with $m=p^km'$ and $(m',p)=1$. It is easy to check that 
\begin{equation}
	T^{\mathbf{H},g}_{m}(\Psi\vert_{\mathcal{D}}) = \Psi_{m}\vert_{\mathcal{D}} \text{ and } \Psi_{m}\in V_{\pi}^{K(m)}. \nonumber
\end{equation}
After extending $\xi_{\pi}$ multiplicatively, one can apply Lemma~\ref{important} inductively.  This yields
\begin{equation}
		\int_{X} \Psi(x)\overline{\Psi_{m}(x)}dx =  \xi_{\pi}(m)\cdot  \Vert \Psi\Vert_X^2,\label{importiatn_ext}
\end{equation}
for $(m,   2D_{B_1}D_F)=1$  such that $g_p$ is aligned and $B_{1,p}$ is split for all $p\mid m$, where $\xi_{\pi}(m)$ is extended by multiplicativity.

\section{The spectral expansion}

We now combine the results from the previous sections and establish a spectral identity, which is the main engine for our applications below. 

Keeping the notation from the previous sections we will let $\pi$ be a cuspidal automorphic representation of $\mathbf{G}(\mathbb{A})$ and take $0\neq \Psi\in V_{\pi}^K$. We let $\pi^{\flat}$ and $\Psi^{\flat}\in V_{\pi^{\flat}}^{\tilde{K}^{\flat}}$ be as constructed in Section~\ref{sec3}.

Let $\mathcal{D}=(\mathbf{H},g)$ be a datum,  consider $(m,   2D_{B_1}D_F)=1$ and assume that  $g_p$ is aligned and $B_{1,p}$ is split for all $p\mid m$. Recall the definition of $\Psi\vert_{\mathcal{D}}$ and $\Psi_m$.

We write $X_{K(m)} = X/K(m)$ and write the spectral expansion of $L^2(X_{K(m)})$ as 
\begin{equation}
	\sum_{U \in \widehat{X}_{K(m)}}\mathcal{V}_U .\nonumber
\end{equation}
For notational convenience we write $\widehat{X}_{K(m)}^{\circ}$ for the part of the spectral expansion that is orthogonal to the constant function.
Similarly we set $Y_{U_{g}} = \mathbf{H}(\mathbb{Q})\backslash \mathbf{H}(\mathbb{A})/U_ {g}$ and express $L^2(Y_{U_{ g}})$ as
\begin{equation}
	\sum_{\varpi\in \widehat{Y}_{U_{ g}}}\mathcal{V}_\varpi .\nonumber
\end{equation}
Again we write $\widehat{Y}_{U_{g}}^{\circ}$ 
for the part of the decomposition that is orthogonal to the constant function. 

Using the Plancherel formula for $L^2(Y_{U_{g}})$ we can compute
\begin{align}
	\sqrt{m}\cdot & \sum_{\varpi \in \widehat{Y}_{U_{g}}} \lambda_{\varpi}(m)\cdot \vert \langle \Psi\vert_{\mathcal{D}},\varpi\rangle\vert^2  =  \sum_{\varpi \in \widehat{Y}_{U_{ g}}}  \langle \Psi\vert_{\mathcal{D}},\varpi\rangle\cdot \langle T_m^{\mathbf{H},g}\varpi, \Psi\vert_{\mathcal{D}}\rangle  \nonumber \\
	&= \sum_{\varpi \in \widehat{Y}_{U_{ g}}}  \langle \Psi\vert_{\mathcal{D}},\varpi\rangle\cdot \langle \varpi, T_m^{\mathbf{H},g}\Psi\vert_{\mathcal{D}}\rangle   \nonumber  = \langle \Psi\vert _{\mathcal{D}}, T_m^{\mathbf{H},g}\Psi\vert_{\mathcal{D}}\rangle = \int_{Y_{\mathcal{D}}}\Psi \cdot \overline{\Psi_m}d\mu_{\mathcal{D}}.\nonumber
\end{align}
On the other hand we can spectrally expand $\Psi \cdot \overline{\Psi_m} \in L^2(X_{K(m)})$ and obtain
\begin{align}
	\int_{Y_{\mathcal{D}}}\Psi \cdot \overline{\Psi_m}d\mu_{\mathcal{D}} &= \sum_{U \in \widehat{X}_{K(m)}} \langle \Psi \cdot \overline{\Psi_m},U\rangle\cdot  \int_{Y_{\mathcal{D}}}Ud\mu_{\mathcal{D}} \nonumber \\
	&=	\int_{X}\Psi(x)\overline{\Psi_m(x)}dx+\sum_{U \in \widehat{X}_{K(m)}^{\circ}} \langle \Psi \cdot \overline{\Psi_m},U\rangle\cdot  \int_{Y_{\mathcal{D}}}Ud\mu_{\mathcal{D}}.\nonumber 
\end{align}
Combining both sides yields  
\begin{multline}
		\sigma_1(m)\Big\vert \int_{Y_{\mathcal{D}}}\Psi d\mu_{\mathcal{D}}\Big\vert^2 + \sqrt{m}\cdot \sum_{\varpi \in \widehat{Y}_{U_{ g}}^{\circ}} \lambda_{\varpi}(m)\cdot \vert \langle \Psi\vert_{\mathcal{D}},\varpi\rangle\vert^2  \\
		= 	\int_{X}\Psi(x)\overline{\Psi_m(x)}dx+\sum_{U \in \widehat{X}_{K(m)}^{\circ}}  \langle \Psi \cdot \overline{\Psi_m},U\rangle\cdot  \int_{Y_{\mathcal{D}}}Ud\mu_{\mathcal{D}} .\nonumber \nonumber
\end{multline}
We can combine this with the Ichino-Ikeda formula as recorded in Corollary \ref{exP_II}, the bounds for $Y_{\mathcal{D}}$-periods as in    Corollary~\ref{cor:est}  and our computation from Lemma~\ref{important} and its multiplicative extensions \eqref{importiatn_ext}. This gives a precise version of the identity \eqref{spec}.   We recall the definition of $\delta(\pi^{\flat},\sigma)$ from  Corollary \ref{exP_II}. 
\begin{theorem}\label{prop2}
There exist constants $A, \kappa > 0$ with the following property. Suppose that $g$ is aligned and that $S=\{p\mid 2D_{B_1}D_F\} \cup \{\infty\}$. Then for $(m,    2D_{B_1}D_F) = 1$ we have 
\begin{equation}
	\sqrt{m}\cdot \sum_{\varpi \in \widehat{Y}_{U_{ g}}^{\circ}} \lambda_{\varpi}(m)\cdot \vert \langle \Psi\vert_{\mathcal{D}},\varpi\rangle\vert^2 = \xi_{\pi}(m)\Vert \Psi\Vert^2 + O(D_{B_1}^{-\kappa} m^A).
\end{equation}
Furthermore, if $g_{\infty} = 1$, then
\begin{displaymath}
\begin{split}
&\sqrt{m}  \sum_{\varpi \in \widehat{Y}_{U_{ g}}^{\mathrm{cusp}}} \lambda_{\varpi}(m) \frac{2^{\omega(D_{B_1})}}{\varphi(D_{B_1})} \frac{L^S(\frac{1}{2}, \mathrm{As}(\pi^{\flat})\times \sigma^{\mathrm{JL}})}{L^S(1,\pi^{\flat,\mathrm{JL}},\mathrm{Ad})L^S(1,\sigma^{\mathrm{JL}},\mathrm{Ad})}   \delta(\pi^{\flat},\sigma)
\alpha(\pi_{\infty},\sigma_{\infty})\hspace{-0.5cm} \prod_{\substack{p\mid D_{B_1}\\ p\text{ non-split in }F}}\alpha(\pi_p,\sigma_p)  \\
	&= 	
	\xi_{\pi}(m) + O(D_{B_1}^{-\kappa} m^A).
	\end{split}
	\end{displaymath}
\end{theorem}

The proof of Theorem \ref{thm1} will only use the second formula, the proof of Theorem \ref{thm3} will only use the first formula. In particular, our simultaneous equidistribution result is ``$L$-function-free''. 

 \section{Proof of Theorem \ref{thm1}}

Without loss of generality we may assume that $g_{\infty} = 1$. The first statement  follows directly from  Theorem \ref{prop2} with $D = D_{B_1}$ by putting $m=1$, so that
$$\sum_{\varpi \in \widehat{Y}_{U_{ g}}^{\mathrm{cusp}}}  \frac{2^{\omega(D)}}{\varphi(D)} \frac{L^S(\frac{1}{2}, \mathrm{As}(\pi^{\flat})\times \sigma^{\mathrm{JL}})}{L^S(1,\pi^{\flat,\mathrm{JL}},\mathrm{Ad})L^S(1,\sigma^{\mathrm{JL}},\mathrm{Ad})} \cdot \delta(\pi^{\flat},\sigma)
\alpha(\pi_{\infty},\sigma_{\infty})   \gg 1$$
for $D$ sufficiently large. 

\medskip

The second statement uses amplification. Again we use   Theorem \ref{prop2} with $D = D_{B_1}$.  Let $\log L \asymp \log D$ be a parameter to be determined later. Let $\varpi_0 \in  \widehat{Y}_{U_{ g}}^{\circ} $ and $\sigma_0$ the corresponding cuspidal automorphic representation of $\mathbf{H}$. For $\varpi \in  \widehat{Y}_{U_{ g}}^{\circ}$ we choose the standard amplifier
$$A_\varpi := \Bigl|\sum_{ \substack{p \leq L\\ p \nmid 2DD_F} } \lambda_\varpi(p) x(p)\Bigr|^2 +  \Bigl|\sum_{\substack{p \leq L\\ p \nmid 2DD_F}} \lambda_\varpi(p^2) x(p^2)\Bigr|^2, \quad x(n) = \text{sgn}(\lambda_{\varpi_0}(n)).$$
 Then  
\begin{equation}\label{lowerbound}
A_{\varpi_0} = \Bigl(\sum_{\substack{ p\leq L\\ p \nmid 2D_FD} } |\lambda_{\varpi_0}(p) |\Bigr)^2 +  \Bigl(\sum_{\substack{ p\leq L\\ p \nmid 2DD_F} } |\lambda_{\varpi_0}(p^2)|  \Bigr)^2 \geq \frac{1}{2} \Bigl(\sum_{\substack{ p\leq L\\ p \nmid 2DD_F} } |\lambda_{\varpi_0}(p)| + |\lambda_{\varpi_0}(p^2)| \Bigr)^2 \gg \frac{L^2}{(\log L)^2}
\end{equation}
by the prime number theorem and the usual Hecke relation $\lambda_{\varpi_0}(p)^2 = 1 + \lambda_{\varpi_0}(p^2)$ for unramified primes.  On the other hand, by the same Hecke relations we have 
\begin{displaymath}
\begin{split}
A_\varpi= &\sum_{\substack{ p \leq L \\ p \nmid 2DD_F}} (x(p)^2 + x(p^2)^2)+ \sum_{ \substack{p_1, p_2 \leq L \\ p_1,p_2 \nmid 2DD_F}} \left(x(p_1)x(p_2) + \delta_{p_1 = p_2} x(p_1^2) x(p_2^2)\right) \lambda_\varpi(p_1p_2) \\
&+ \sum_{ \substack{p_1, p_2 \leq L \\ p_1,p_2 \nmid 2DD_F}}x(p_1^2) x(p_2^2) \lambda_\varpi(p_1^2p_2^2).
\end{split}
\end{displaymath}
Using the standard bound  $L(1, \sigma^{\text{JL}}, \text{Ad}) \ll D^{\varepsilon}$,   we conclude by positivity
 \begin{displaymath}
\begin{split}
&L^{2-\varepsilon} L \Big(\frac{1}{2}, \mathrm{As}(\pi^{\flat})\times \sigma_0^{\mathrm{JL}}\Big) \ll D^{\varepsilon} A_{\varpi_0}L^S\Big(\frac{1}{2}, \mathrm{As}(\pi^{\flat})\times \sigma_0^{\mathrm{JL}}\Big)\\
&\ll_{\pi^{\flat}, \sigma_{\infty}} D^{1+2\varepsilon} \sum_{\varpi \in \widehat{Y}_{U_{ g}}^{\mathrm{cusp}}}A_{\varpi}\cdot\frac{2^{\omega(D)}}{\varphi(D)} \frac{L^S(\frac{1}{2}, \mathrm{As}(\pi^{\flat})\times \sigma^{\mathrm{JL}})}{L^S(1,\pi^{\flat,\mathrm{JL}},\mathrm{Ad})L^S(1,\sigma^{\mathrm{JL}},\mathrm{Ad})} \cdot \delta(\pi^{\flat},\sigma)
\alpha(\pi_{\infty},\sigma_{\infty}) \\
& \ll D^{1+2\varepsilon}\Big(L + \sum_{ \substack{p_1, p_2 \leq L \\ p_1,p_2 \nmid 2DD_F}} \frac{|\xi_{\pi}(p_1p_2)|}{\sqrt{p_1p_2}} +  \sum_{ \substack{p_1, p_2 \leq L \\ p_1,p_2 \nmid 2DD_F}} \frac{|\xi_{\pi}(p_1^2p_2^2)|}{p_1p_2}   +D^{-\kappa} L^{A'}\Big)
\end{split}
\end{displaymath}
for some $A' > 0$.  Combining Lemma \ref{important} with \eqref{eq:formula_asai_coeff} and    non-trivial   bounds towards Ramanujan, we obtain $\xi_{\pi}(m) \ll m^{1/2 - \rho}$ for some $\rho > 0$. 
Choosing $L$ a sufficiently small positive power of $D$, we see 
$L(\frac{1}{2}, \mathrm{As}(\pi^{\flat})\times \sigma_0^{\mathrm{JL}}) \ll D^{1-\delta}$ for some $\delta > 0$, as desired. 

\section{Proof of Theorem \ref{thm3}} 

We work out the details in the sketch provided in Section \ref{sec14}. We assume some familiarity with \cite{BBR}. Using the notation of Proposition \ref{eff_equi} we show the following more general result. Let $B_2$ over $F$ and $\tilde{B}_2$ over $\tilde{F}$ be quaternion algebras over two distinct quadratic fields $F$, $\tilde{F}$, and define the corresponding groups $\mathbf{G}$, $\tilde{\mathbf{G}}$. 
Let $\mathcal{D} = (\mathbf{H} ,i,g)$, $\tilde{\mathcal{D}} = (\mathbf{H},\tilde{i},\tilde{g})$ be data where $g$ and $ \tilde{g}$ are aligned with respect to the same maximal orders in $B_1$ and have the same archimedean stabilizer, and $i : \mathbf{H} \rightarrow \mathbf{G}$, $\tilde{i} : \mathbf{H} \rightarrow \tilde{\mathbf{G}}$. In particular, we have $U_g = U_{\tilde{g}}$. 
Assume the conditions and restrictions specified at the beginning of Section \ref{sec2}  for both data; in particular, the discriminant $D = D_{B_1}$ of $B_1$ underlying $\mathbf{H}$ is contained in $\text{Adm}(D_{B_2}, F) \cap \text{Adm}(D_{\tilde{B}_2}, \tilde{F})$. We embed $\mathbf{H}(\Bbb{Q}) \backslash \mathbf{H}(\Bbb{A}) \rightarrow X_K \times \tilde{X}_{\tilde{K}}$ with $h \mapsto (i(h)g, \tilde{i}(h) \tilde{g})$ and call the image $Y_{\mathcal{D}, \tilde{\mathcal{D}}}$. 


\begin{theorem}\label{thm-general}   The set $Y_{\mathcal{D}, \tilde{\mathcal{D}}}$  equidistributes in $X_K \times \tilde{X}_{\tilde{K}}$ as $D \rightarrow \infty$ through $\text{\rm Adm}(D_{B_2}, F) \cap \text{\rm Adm}(D_{\tilde{B}_2}, \tilde{F})$. 
\end{theorem}

This implies Theorem \ref{thm3} upon choosing $g_f \in \mathbf{G}(\Bbb{A}_f)$, $ \tilde{g}_f \in \tilde{\mathbf{G}}(\Bbb{A}_f)$ as the images of $h, \tilde{h} \in \text{GSpin}(V)(\Bbb{A}_f)$ under the map $\text{GSpin}(V) \rightarrow {\rm SO}(V)$. The assumptions before Theorem \ref{thm3} imply that $g, \tilde{g}$ are aligned and all orders maximal.




\begin{proof} Let $\pi, \tilde{\pi}$ be cuspidal automorphic representations on $\mathbf{G}$, $\tilde{\mathbf{G}}$ and let $\Psi \in V_{\pi}$, $\tilde{\Psi} \in V_{\tilde{\pi}}$ be $L^2$-normalized spherical vectors. 
By Weyl's criterion, we need to obtain non-trivial bounds for 
$$\mathcal{I} = \int_{Y_{\mathcal{D}, \tilde{\mathcal{D}}}}  \Psi\overline{\tilde{\Psi}} d\mu.$$
Note that we restrict directly to cuspidal representations, since if one of them is trivial, the desired bound follows directly from Corollary \ref{cor:est}. 
\medskip

As in \cite[Section 5.2]{BBR} let $E_{\ell}(x) = \sum_{j=0}^{\ell} \frac{x^j}{j!}$, so that $E_{\ell}(x) E_{\ell}(-x) \geq 1$ for positive, even $\ell$; see \cite[Lemma 5.2]{BBR}. Let $P_1, \ldots, P_R$ be disjoint sets of primes and for $1 \leq j \leq R$ let $N_j$ be the set of numbers composed of prime factors in $P_j$. Let $\ell_1, \ldots, \ell_R$ be positive even numbers. 
For real numbers $x_1(p), x_2(p)$ to be defined later (for now we only assume that they grow at most polynomially in $p$) and $\varpi \in \widehat{Y}_{U_{ g}}^{\circ}$ 
consider a mollifier
  \begin{displaymath}
\begin{split}
P(\varpi) &= \prod_{j=1}^RE_{\ell_j} \Big( \frac{1}{2} \sum_{p \in P_j} \frac{(x_2(p) - x_1(p))\lambda_\varpi(p)}{p^{1/2}}\Big)\\
& =  \sum_{\substack{n_1 \in N_1\\ \Omega(n_1) \leq \ell_1}} \cdots \sum_{\substack{n_R \in N_R\\ \Omega(n_R) \leq \ell_R}}  \frac{\tilde{x}(n_1 \cdots n_R)\tilde{\lambda}_\varpi(n_1 \cdots n_R)}{ 2^{\Omega(n_1 \cdots n_R)} \omega(n_1 \cdots n_R) (n_1 \cdots n_R)^{1/2}}
\end{split}
\end{displaymath}
where 
\begin{itemize}
\item $\tilde{\lambda}_\varpi$ is the completely multiplicative function with $\tilde{\lambda}_\varpi(p) = \lambda_\varpi(p)$, 
\item $\tilde{x}$ is the completely multiplicative function with $\tilde{x}(p) =x_2(p) - x_1(p)$
\item  and $\omega$ is the  multiplicative function with $\omega(p^\alpha) = \alpha!$. 
\end{itemize}
Correspondingly we write $$\tilde{T}^{\mathbf{H}, g}_n = \prod_{p^{\alpha} \parallel n} (T^{\mathbf{H}, g}_p)^{\alpha} = \sum_{d \mid n} c_{d, n} \frac{\sqrt{n}}{\sqrt{d}} T^{\mathbf{H}, g}_d$$ 
for certain $c_{d, n} \in \Bbb{N}_0$, using   the Hecke relations. 
 Recall the definition of $ \xi_{\pi}(n)$ from Lemma \ref{important} and the subsequent formula \eqref{importiatn_ext} and define correspondingly 
$$\tilde{\xi}_{\pi}(n) =   \sum_{d\mid n} c_{d, n}  \frac{\sqrt{n}}{\sqrt{d}}  \xi_{\pi}(d).$$
For now we only assume that $\tilde{\xi}_\pi(n)$ is multiplicative in $n$ and grows at most polynomially in $n$.  

We now make the same choices as in \cite[Section 5.4]{BBR} for $R$, $P_j$ and $\ell_j$, namely for some parameter $B\geq 1$, some suitable constant\footnote{As in \cite{BBR}, $C_0 = 30$ does the job, but we do not need to specify this.} $C_0$ and some sufficiently large constant $C > 2\max(D_{F_1}, D_{F_2})$ such that $(2C_0B^2 \log C)^2 < C$ we choose  
\begin{itemize}
\item  $\ell_1 = 2[C_0 B^2 \log\log D]$, $\ell_{j+1} = 2[C_0 B^2 \log \ell_j]$;
\item  $R$ maximal so that $\ell_R > C$;
\item $P_1$ the set of primes in $[C, D^{1/\ell_1^2}]$, $P_j$ the set of primes in $(D^{1/\ell_{j-1}^2}, D^{1/\ell_j^2}]$, always not dividing $D_{B_1}$ satisfying $\max(|\tilde{\xi}_{\pi_1}(p) |,|\tilde{\xi}_{\pi_2}(p) |)  \leq B$. 
\end{itemize}

By Parseval, Corollary \ref{cor:est}  and Cauchy--Schwarz we conclude
\begin{displaymath}
\begin{split}
\mathcal{I} & =    \sum_{\varpi \in \hat{Y}_{U_g}}  \langle \Psi|_{\mathcal{D}}, \varpi \rangle  \langle  \varpi, \tilde{\Psi}|_{\mathcal{D} }\rangle =    \sum_{\varpi \in \hat{Y}^{\circ}_{U_g}}  \langle \Psi|_{\mathcal{D}}, \varpi \rangle  \langle  \varpi, \tilde{\Psi}|_{\tilde{\mathcal{D}} }\rangle + O(D^{-\delta}), \\
|I| & \leq  \Big( \sum_{\varpi \in \hat{Y}^{\circ}_{U_g}} |\langle \Psi|_{\mathcal{D}}, \varpi \rangle|^2 P(\varpi) \Big)^{1/2}\Big( \sum_{\varpi \in \hat{Y}^{\circ}_{U_g}} |\langle   \tilde{\Psi}|_{\tilde{\mathcal{D}}}, \varpi \rangle|^2 P^{-1}(\varpi) \Big)^{1/2} + O(D^{-\delta}).
\end{split}
\end{displaymath}
By Theorem~\ref{prop2}, the first parenthesis is
\begin{displaymath}
\begin{split}
\mathcal{I}_1 &:=\sum_{\substack{n_1 \in N_1\\ \Omega(n_1) \leq \ell_1}} \cdots \sum_{\substack{n_R \in N_R\\ \Omega(n_R) \leq \ell_R}}       \frac{\tilde{x}(n_1 \cdots n_R)}{ 2^{\Omega(n_1 \cdots n_R)} \omega(n_1 \cdots n_R) (n_1 \cdots n_R)^{1/2}}\sum_{\varpi \in \hat{Y}_{U_g}^{\circ}} |\langle \Psi|_{\mathcal{D}}, \varpi \rangle|^2 \tilde{\lambda}_{\varpi}(n_1 \cdots n_R)\\
& =   \sum_{\substack{n_1 \in N_1\\ \Omega(n_1) \leq \ell_1}} \cdots \sum_{\substack{n_R \in N_R\\ \Omega(n_R) \leq \ell_R}}       \frac{\tilde{x}(n_1 \cdots n_R)\tilde{\xi}_{\pi_1}(n_1 \cdots n_R) }{ 2^{\Omega(n_1 \cdots n_R)} \omega(n_1 \cdots n_R) (n_1 \cdots n_R) }   + O(D^{-\delta'})   
\end{split}
\end{displaymath}
for some sufficiently small $\delta' > 0$. The error estimate follows from our parameter choice and Theorem~\ref{prop2} (as well as polynomial growth of $\tilde{x}(n)$ and $\tilde{\xi}_{\pi_1}(n)$) as in \cite[Proposition 5.1]{BBR}. We write the main term as
$$\prod_{j=1}^R \mathcal{P}_j, \quad \mathcal{P}_j =  \sum_{\substack{n_j \in N_j\\ \Omega(n_j) \leq \ell_j}} \      \frac{\tilde{x}(n_j)\tilde{\xi}_{\pi_1}(n_j) }{ 2^{\Omega(n_j)} \omega(n_j) n_j }.$$
We define 
$$\mathcal{E}_j =  \sum_{n_j \in N_j }     \frac{\tilde{x}(n_j)\tilde{\xi}_{\pi_1}(n_j) }{ 2^{\Omega(n_j)} \omega(n_j) n_j }.$$

We now compute $\tilde{\xi}_{\pi_1}$ a bit more precisely. Recall our assumption $|\tilde{\xi}_{\pi_1}(p)| \leq B$. By Lemma \ref{important}, the Hecke relations  and simple bounds towards Ramanujan we have 
\begin{equation*}
 \tilde{\xi}_{\pi_1}(p)=  \xi_{\pi_1}(p) = \lambda^{\text{As}}_{\pi_1^{\flat}}(p) + O(p^{-1}), \quad 
\tilde{\xi}_{\pi_1}(p^2) =   p  + \xi_{\pi_1}(p^2)  = p + O(p^{1/2}), \quad  \tilde{\xi}_{\pi_i}(p^{\alpha}) \ll O(1)^{\alpha} p^{\alpha/2}. 
 \end{equation*}
 Then we see (cf.\ \cite[Lemma 5.5 \& 5.6]{BBR})
\begin{displaymath}
\begin{split}
 &  \mathcal{E}_j  = \prod_{p \in P_j}   \Big(1 +  \frac{(x_2(p) - x_1(p)) \xi_{\pi_1}(p)}{2p} + \frac{(x_2(p) - x_1(p))^2 }{8p} + O \Big( \frac{1}{p^{3/2}}\Big) \Big)  \leq \exp\Big( \sum_{p \in P_j} \frac{O(B^2)}{p} \Big), \\
   & |\mathcal{P}_j - \mathcal{E}_j |\leq 2^{-\ell_j} \exp\Big( \sum_{p \in P_j} \frac{O(B^2)}{p} \Big).
   \end{split}
   \end{displaymath}
 As in \cite[Section 5.8]{BBR}, we conclude
 $$\mathcal{I}_1 \ll  \prod_p \Big(1 +  \frac{(x_2(p) - x_1(p)) \xi_{\pi_1}(p)}{2p} + \frac{(x_2(p) - x_1(p))^2 }{8p}   \Big)$$
and similarly for the second parenthesis
$$\mathcal{I}_2 \ll  \prod_p \Big(1 -  \frac{(x_2(p) - x_1(p)) \xi_{\pi_2}(p)}{2p} + \frac{(x_2(p) - x_1(p))^2  }{8p}  \Big),$$
so that 
$$|\mathcal{I} |\leq |\mathcal{I}_1|^{1/2} |\mathcal{I}_2|^{1/2} \ll  \prod_p \Big(1 - \frac{(x_2(p) - x_1(p))(\xi_2(p) - \xi_1(p))}{4p} +  \frac{(x_1(p) - x_2(p))^2  }{8p} \Big).$$
The optimal choice is
$$ x_i(p) = \xi_{\pi_i}(p) $$
which gives us
$$\mathcal{I}  \ll  \prod_{\substack{C < p < D^{\delta}, p \nmid D \\  \max(| \lambda^{\text{As}}_{\pi_1^{\flat}}(p) |,| \lambda^{\text{As}}_{\pi_2^{\flat}}(p) |)  \leq B-1}  } \Big(1 - \frac{ ( \lambda^{\text{As}}_{\pi_1^{\flat}}(p)-  \lambda^{\text{As}}_{\pi_2^{\flat}}(p) )^2}{8 p}\Big)$$
for some sufficiently large constant $C$ and some sufficiently small constant $\delta$, both depending on the fixed representations
 $\pi_1^\flat$ over $F_1$ and $\pi_2^\flat$ over $F_2$ for two distinct quadratic fields $F_1, F_2$. We can drop the condition $p \nmid D$ at the cost of a factor $(\log\log D)^{O_B(1)}$. 

To this end we distinguish two cases according to the condition in Lemma \ref{twoAsai}. Let us first assume that $\pi_1^{\flat}$, $\pi_2^{\flat}$ are base change from the same cuspidal automorphic representation $\tau$ on ${\rm GL}_2(\Bbb{Q})$, up to a Hecke character. In this case we have 
\begin{displaymath}
\begin{split}
 &\sum_{\substack{C < p < D^{\delta}  \\  \max(| \lambda^{\text{As}}_{\pi_1^{\flat}}(p) |,| \lambda^{\text{As}}_{\pi_2^{\flat}}(p) |)  \leq B-1}  }  \frac{ ( \lambda^{\text{As}}_{\pi_1^{\flat}}(p)-  \lambda^{\text{As}}_{\pi_2^{\flat}}(p) )^2}{ 8p} \geq  \sum_{\substack{C < p < D^{\delta}  \\   | \lambda_{\text{Ad} \tau}(p) | \leq B -2} }  \frac{ \frac{1}{2}(1- \eta_1(p)  \eta_2(p))  }{ 2p}  
 \end{split}
 \end{displaymath}
where $\eta_1, \eta_2$ are the two quadratic characters associated to $F_1, F_2$ and $\frac{1}{2}(1- \eta_1(p)  \eta_2(p))$ is for unramified primes the characteristic function on primes that are split in one field and inert in the other. The previous display can be bounded from below by
$$\geq  \sum_{ C < p < D^{\delta}   }  \frac{ \frac{1}{2}(1- \eta_1(p)  \eta_2(p)) - \frac{1}{(B-2)^2}\lambda_{\text{Ad} \tau}(p)^2  }{ 2p}  , 
$$
 since primes with $ | \lambda_{\text{Ad} \tau}(p) | > B -2$ are counted with a negative weight. Using that $L(s, \text{Ad}  \tau \otimes  \text{Ad} \tau)$ is meromorphic at $s=1$ with some fixed pole order at $s=1$, the above is
 $$\geq \Big(\frac{1}{4} - \frac{O(1)}{(B-2)^{2}}\Big)  \log\log D,$$
 and the claim follows upon choosing $B$ sufficiently large. 
 
 Let us now assume that $\pi_1^{\flat}$, $\pi_2^{\flat}$ do not come from the same ${\rm GL}(2)$ representation by base change. Then by the same trick we have
 \begin{displaymath}
\begin{split}
 &\sum_{\substack{C < p < D^{\delta}  \\  \max(| \lambda^{\text{As}}_{\pi_1^{\flat}}(p) |,| \lambda^{\text{As}}_{\pi_2^{\flat}}(p) |)  \leq B-1}  }  \hspace{-0.9cm}\frac{ ( \lambda^{\text{As}}_{\pi_1^{\flat}}(p)-  \lambda^{\text{As}}_{\pi_2^{\flat}}(p) )^2}{ 8p}   \geq \sum_{\substack{C < p < D^{\delta}  \\  p \text{ split in } F_1F_2}  }  \hspace{-0.2cm}\frac{ ( \lambda^{\text{As}}_{\pi_1^{\flat}}(p)-  \lambda^{\text{As}}_{\pi_2^{\flat}}(p) )^2 - \frac{4}{(B-1)^2} (\lambda^{\text{As}}_{\pi_1^{\flat}}(p)^4 +  \lambda^{\text{As}}_{\pi_2^{\flat}}(p)^4) }{ 8p} 
  \end{split}
 \end{displaymath}
 since again primes with $ \max(| \lambda^{\text{As}}_{\pi_1^{\flat}}(p) |,| \lambda^{\text{As}}_{\pi_2^{\flat}}(p) |)  > B-1$ are counted with a negative weight. By Lemma \ref{twoAsai} we conclude that ${\rm BC}_{F_1F_2/\Bbb{Q}}(\text{As}(\pi_1^{\flat})) \not\cong {\rm BC}_{F_1F_2/\Bbb{Q}}(\text{As}(\pi_2^{\flat}))$, and so by Rankin--Selberg theory we conclude that 
 $$\sum_{\substack{C < p < D^{\delta}  \\  p \text{ split in } F_1F_2}  }  \frac{ ( \lambda^{\text{As}}_{\pi_1^{\flat}}(p)-  \lambda^{\text{As}}_{\pi_2^{\flat}}(p) )^2   }{ 8p} \geq \frac{1+ o(1)}{16} \log\log D.$$
On the other hand, if $p = \mathfrak{p}\overline{ \mathfrak{p}}$ is split in $F_1$, then
$$\lambda^{\text{As}}_{\pi_1^{\flat}}(p)^4  = \lambda_{\pi_1^{\flat}}(\mathfrak{p})^4\lambda_{\pi_1^{\flat}}(\overline{\mathfrak{p}})^4$$
and the $L$-function $L(s, (\pi_1^{\flat})^{\otimes 4} \otimes  ((\pi_1^{\flat})^{\sigma})^{\otimes 4} )$ (where $\sigma$ is the Galois automorphism of $F_1$) is known to be meromorphic at $s=1$ with some fixed pole order. The same holds for $\pi_2^{\flat}$, and we conclude that
$$\sum_{\substack{C < p < D^{\delta}  \\  p \text{ split in } F_1F_2}  }  \frac{  \frac{4}{(B-1)^2} (\lambda^{\text{As}}_{\pi_1^{\flat}}(p)^4 +  \lambda^{\text{As}}_{\pi_2^{\flat}}(p)^4) }{ 8p}  \leq \frac{O(1)}{B^2} \log\log D.$$
Choosing $B$ sufficiently large shows in total
$$\mathcal{I} \ll  (\log\log D)^{O_B(1)} \exp\Big(-\frac{1}{20} \log\log D\Big)$$
which tends to 0 as $D \rightarrow \infty$. 
 \end{proof}


\end{document}